\documentclass[hidelinks,onefignum,onetabnum]{siamart251216}

\usepackage{amsfonts,amssymb}
\usepackage{tikz}
\usepackage{capt-of}
\usepackage{algorithmic}
\usepackage{subfigure}
\usepackage{xcolor}
\usepackage[normalem]{ulem}        

\newsiamthm{assumption}{Assumption}
\newsiamremark{remark}{Remark}
\newsiamremark{example}{Example}

\DeclareMathOperator{\Tr}{Tr}
\DeclareMathOperator{\Ran}{Ran}
\DeclareMathOperator{\Id}{Id}
\DeclareMathOperator{\diag}{diag}

\headers{Cluster-Wise Self-Consistent Field Algorithm}
{L. Chen, Q. Liang, and X. Xu}

\title{A Cluster-Wise Self-Consistent Field Algorithm for the Manifold
Optimization Problem\thanks{Submitted to the editors DATE.}}

\author{Longxi Chen\thanks{School of Mathematical Sciences, Tongji
University, Shanghai 200092, China and Key Laboratory of Intelligent
Computing and Applications (Tongji University), Ministry of Education
(\email{2311743@tongji.edu.cn}, \email{qigang\_liang@tongji.edu.cn},
\email{xuxj@tongji.edu.cn}).}
\and Qigang Liang\footnotemark[2]
\and Xuejun Xu\footnotemark[2]
}

\ifpdf
\hypersetup{
  pdftitle={A Cluster-Wise Self-Consistent Field Algorithm for the
  Manifold Optimization Problem},
  pdfauthor={Longxi Chen, Qigang Liang, and Xuejun Xu}
}
\fi

\begin{document}

\maketitle

\begin{abstract}
We propose and analyze a cluster-wise self-consistent field (SCF) algorithm for manifold optimization problems arising from nonlinear eigenvalue models.
The method partitions the target occupied spectrum into clusters and updates the associated subspaces sequentially,
allowing either a common damping parameter or cluster-dependent step sizes.
We derive the full cluster-wise sweep and prove local linear convergence under step-size conditions determined by the individual cluster blocks, 
with the convergence rate independent of gaps within each cluster.
The admissible step sizes of the proposed method are no smaller than the corresponding step-size bounds for the damped SCF iteration.
We further analyze the optimal step-size conditions through gaps between cluster and virtual spectra.
Numerical experiments in electronic structure calculations,
including Hartree--Fock and Kohn--Sham models,
support our theoretical findings.
\end{abstract}



\section{Introduction}
\label{sec:intro}

This paper is concerned with the numerical solution of the manifold optimization problem
\begin{equation}
  \min\big\{E(P) \;\big|\;
  P\in\mathbb{R}^{N_b\times N_b},\;
  P^2=P=P^T,\;\Tr(P)=N\big\},
  \label{eq:intro_problem}
\end{equation}
consisting of minimizing a smooth functional $E$ over the set of rank-$N$ orthogonal projectors,
where $N_b$ is the matrix order,
$N\ll N_b$,
and $\Tr$ denotes the trace.
Each projector $P$ represents an $N$-dimensional subspace.
Hereafter we use the term occupied for the states in this target subspace and virtual for those in its orthogonal complement, 
following electronic structure terminology.
Problem (\ref{eq:intro_problem}) arises in many applications,
most notably in the context of electronic structure calculation,
where $P$ is the one-body density matrix,
the columns of the occupied orbital matrix form the base of $\Ran(P)$,
and $E(P)$ represents the electronic energy,
up to a fixed positive scaling and an additive constant.
For these models,
the energy consists of a linear one-electron term and a nonlinear interaction term,
$E(P)=\Tr(hP)+E_{\rm nl}(P)$,
where $h$ is a fixed symmetric matrix.
Specific instances include the Hartree--Fock and Kohn--Sham density functional theory (DFT) models~\cite{LCD+03,HJO13,LLY19,Mar20,SSS10},
as well as the Gross--Pitaevskii equation for Bose--Einstein condensates~\cite{ALT17,BC13,BD04,BT03,DP17,HP20}.
It also appears in other contexts such as low-rank matrix approximation and subspace tracking~\cite{AMS08,EAS98}.

At a stationary point $P_*$,
the first-order optimality condition reduces to the nonlinear eigenvalue problem $H(P_*)\phi_i=\epsilon_i\phi_i$,
where $H(P)=\nabla E(P)$ is the mean-field Hamiltonian (Fock matrix).
The eigenvectors (also called orbitals) $\phi_i$'s represented by $P_*$ span $\Ran(P_*)$.
For ground-state energy minimization,
we seek the subspace associated with the $N$ lowest eigenvalues.
Since the Hamiltonian $H(P)$ depends on the occupied projector $P$,
the eigenvalue problem must be solved self-consistently.
This dependence motivates two broad classes of iterative algorithms including self-consistent field (SCF) methods~\cite{BLL22,CLB00a,LWWY14,YGM09} and direct minimization methods~\cite{DLZZ17,YMW07,ZZWZ14,ZBJ15}.

The SCF iteration is an original and most widely used approach introduced by Hartree~\cite{Har28} and formalized by Roothaan~\cite{Roo51} and McWeeny~\cite{McW56}.
At each iteration,
one diagonalizes the Hamiltonian $H(P^k)$ built from the current iterate and constructs $P^{k+1}$ from the $N$ lowest eigenvectors of $H(P^k)$.
When the nonlinearity is weak,
namely,
the spectral radius of the linearized SCF map is less than one,
this simple procedure converges.
However,
it is well known that the plain SCF iteration often fails to converge for systems with strong electron--electron interaction or small spectral gaps.
A comprehensive mathematical analysis of this failure for the Hartree--Fock model is given by Canc\`es and Le Bris~\cite{CLB00a}.

A natural remedy is to damp the iteration by mixing the old and new density matrices

\[P^{k+1}=R(P^k+\beta\Pi_{P^k}(\Phi(P^k)-P^k)), \] 
or similar schemes for some step size $0<\beta\le 1$ and a suitable retraction~$R$,
where $\Pi_{P^k}$ is a projection into the tangent space of $P^k$ and $\Phi(P^k)$ is a spectral projector constructed by the lowest $N$ eigenvectors of $H(P^k)$.
The damped SCF iteration converges locally for sufficiently small $\beta$,
as shown in~\cite{CKL21,CLB00a,YGM09}.
Its local convergence rate is governed by the spectrum of $I-\beta J_*$,
where $J_*$ is the Jacobian of the SCF fixed-point residual $P-\Phi(P)$ acting on the tangent space of the Grassmann manifold at the fixed point~\cite{CKL21}.
As analyzed in~\cite{CKL21},
the condition number of $J_*$ depends on the HOMO--LUMO gap,
namely the difference between the lowest unoccupied and highest occupied eigenvalues.
Small spectral gaps can restrict stable step sizes and slow convergence,
a well-documented difficulty in practice~\cite{Rud12,WPH19}.
To overcome the slow convergence of the damped SCF,
a variety of acceleration techniques have been developed.
These include Broyden-type and Anderson mixing methods~\cite{And65,Joh88,Sri84},
Pulay's Direct Inversion in the Iterative Subspace (DIIS)~\cite{Pul80,Pul82},
the Optimal Damping Algorithm (ODA)~\cite{CLB00b},
and the Energy-DIIS (EDIIS) scheme~\cite{KSC02}.
Recent mathematical analyses of DIIS-type algorithms may be found in~\cite{CDLS21,RS11}.

A key observation underlying the present work is that the occupied eigenvalues of the converged Hamiltonian $H(P_*)$ exhibit a natural clustering in many systems of practical interest.
For example,
molecular core orbitals have low eigenvalues and are often separated from valence orbitals near the top of the occupied spectrum.
In matrix terms,
the desired invariant subspace contains several separated eigenvalue groups.
A common damping parameter should accommodate the most restrictive group and can slow the updates of other groups.
Meanwhile,
recent developments in interior eigensolvers have enabled increasingly efficient extraction of eigenpairs from prescribed spectral windows~\cite{CL25,LXES19,LY21,LX26,Pol09,ST07,XLLSR24}.
This progress makes it natural to combine efficient interior eigensolvers with the spectral clustering described above,
so that each update targets only the current cluster.
We therefore partition the occupied orbitals into clusters,
update each cluster with its own step size,
and sweep through the clusters sequentially within each outer iteration.
Such a cluster-wise update may be viewed as a block Gauss--Seidel-type iteration of the SCF residual Jacobian.

In this paper,
we propose and analyze a cluster-wise SCF algorithm for the manifold optimization problem~\eqref{eq:intro_problem}.
Our main contributions are as follows.
Firstly,
we present the cluster-wise SCF algorithm (Algorithm~\ref{alg:variable_cluster}),
which updates the occupied subspace by sweeping through spectral clusters,
using spectral projectors to extract and replace individual cluster subspaces.
Secondly,
we derive the linearized action of a single cluster update (Theorem~\ref{thm:single_cluster_derivative}) and compose these derivatives to obtain the linearized full sweep,
which admits an operator splitting of the SCF residual Jacobian $J_*$ into block lower-triangular and complementary parts.
Moreover,
under the assumptions of Theorem~\ref{thm:main_convergence},
we establish local linear convergence.
Let $\beta_m$ denote the step size for updating the $m$-th occupied cluster.
For sufficiently small positive step sizes $\beta_m$
and an initial projector $P^0$ sufficiently close to the target ground-state projector $P_*$,
the iterate $P^k$ after $k$ complete cluster sweeps obeys
\[
    \|P^k-P_*\|_F\le Cq^k\|P^0-P_*\|_F,
    \qquad k\ge0.
\]
The constants $C>0$ and $0<q<1$ depend on cluster partition and fixed step sizes.
In addition, no positive intra-cluster gap (Remark~\ref{rem:gaps}) is required,
as specified in Theorem~\ref{thm:main_convergence}.
The admissible step-size range for each cluster contains the range certified by the corresponding bound for damped SCF (Remark~\ref{rem:step_size}),
and we derive explicit bounds relating the conditioning of each eigenvalue cluster with its gap to the virtual subspace (Proposition~\ref{prop:eigenvalue_bounds}).
These bounds quantify how spectral separation and the local nonlinear response affect damping choices for individual clusters.
Furthermore,
we present numerical experiments on Hartree-Fock and Kohn--Sham DFT models,
confirming our theoretical findings.

The paper is organized as follows.
In Section~\ref{sec:preliminaries},
we recall the necessary background on the manifold optimization problem.
In Section~\ref{sec:algorithm},
we present the cluster-wise SCF algorithms.
In Section~\ref{sec:convergence},
the local convergence theory is established.
Section~\ref{sec:numerics} presents numerical results,
followed by the conclusion in Section~\ref{sec:conclusion}.

\section{Preliminaries}
\label{sec:preliminaries}

In this section,
we first introduce problem settings,
and then present cluster-wise spectral decomposition.
Throughout the paper,
we use real symmetric matrices.
The extension to the complex Hermitian case is straightforward.
We denote by $\langle u,v\rangle:=u^Tv$ the Euclidean inner product of vectors in $\mathbb{R}^{N_b}$,
$\langle X,Y\rangle_F:=\Tr(X^TY)$ the Frobenius inner product of matrices,
$\|\cdot\|_F$ the Frobenius norm,
$\|\cdot\|_{\mathrm{op}}$ the operator norm induced by $\|\cdot\|_F$,
$[A,B]:=AB-BA$ the matrix commutator,
and $I_{N_b}$ the $N_b\times N_b$ identity matrix.

\subsection{Problem settings}

Let
\[
    \mathcal{H} := \{X \in \mathbb{R}^{N_b \times N_b}\mid X^T = X\}
\]
be the space of $N_b\times N_b$ real symmetric matrices.
We equip this space with the Frobenius inner product,
with $\|X\|_F^2=\langle X,X\rangle_F$.
For a fixed number of occupied states $N$,
the feasible set is
\begin{equation}
    \mathcal{M}_N
    := \{P\in\mathcal{H}\mid P^2=P,\ \Tr(P)=N\}.
    \label{eq:manifold}
\end{equation}
Writing $P=UU^T$ with $U^TU=I_N$ shows that this set describes $N$-dimensional subspaces of $\mathbb R^{N_b}$,
independently of the orthonormal basis chosen for each subspace.
This is the projector representation of the Grassmann manifold $\mathrm{Grass}(N,N_b)$,
which is smooth and compact.
We consider the manifold optimization problem with energy $E:\mathcal H\to\mathbb R$,
\begin{equation}
    \min_{P\in\mathcal{M}_N} E(P),
    \qquad E(P)=\Tr(hP)+E_{\rm nl}(P),
    \label{eq:min_problem}
\end{equation}
where $h\in\mathcal H$ is fixed and $E_{\rm nl}:\mathcal H\to\mathbb R$ is twice continuously differentiable on a neighborhood of $\mathcal M_N$.
The trace term is the linear part and $E_{\rm nl}$ contains the nonlinear contribution.

\begin{example}[Hartree--Fock energy]
A discretized Hartree--Fock energy has the form~\cite[Section~2.1]{CLB00a}
\[
    E(P)=\Tr(hP)+\tfrac12\Tr(G(P)P),
\]
where $h$ contains the kinetic and external-potential terms,
and $G:\mathcal H\to\mathcal H$ is a fixed self-adjoint linear map representing the Coulomb and exchange interactions.
Concrete energy functionals and their discretizations are given in~\cite{CCM12,LCD+03,Mar20}.
\end{example}

The gradient is taken in the Frobenius inner product,
so
\begin{align*}
    H(P)&:=\nabla E(P)=h+\nabla E_{\rm nl}(P),\\
    \mathrm dE(P)[Z]&=\langle H(P),Z\rangle_F,
    \qquad Z\in\mathcal H.
\end{align*}
In electronic structure terminology,
$H(P)$ is the mean-field Hamiltonian,
or the Fock matrix in Hartree--Fock theory.
At a stationary point,
$H(P_*)$ leaves $\Ran(P_*)$ invariant.
Choosing an eigenbasis of its restriction to this subspace gives
\begin{equation}
    H(P_*)\phi_i=\epsilon_i\phi_i,\qquad
    { \langle \phi_i,\phi_j\rangle=\delta_{ij}},\qquad
    P_*=\sum_{i\in\mathbb{O}}\phi_i\phi_i^T,
    \label{eq:nonlinear_eigenproblem}
\end{equation}
for some occupied index set $\mathbb{O}$ with $|\mathbb{O}|=N$.
For the ground-state problem,
we select the lowest $N$ eigenstates,
so $\mathbb O=\{1,\ldots,N\}$.
The spectral separation required for the analysis is stated in Assumption~\ref{ass:spectral}.

\begin{remark}[Generalized eigenvalue setting]
\label{rem:generalized}
In most computational settings (e.g.,
finite element or Gaussian basis set discretizations),
the eigenvalue problem~\eqref{eq:nonlinear_eigenproblem} is replaced by the generalized problem $H(P_*)\phi_i=\epsilon_i S\phi_i$ with a symmetric positive definite matrix~$S$,
and the orthonormality condition becomes $\phi_i^TS\phi_j=\delta_{ij}$.
The feasible set is then $\mathcal{M}_N^S:=\{P\in\mathcal{H}\mid PSP=P,\;\Tr(SP)=N\}$.
For theoretical purposes,
the L\"owdin transformation $\tilde P:=S^{1/2}PS^{1/2}$ converts this generalized setting into the standard one~\eqref{eq:manifold},
with $\tilde P\in\mathcal{M}_N$.
Equivalently,
one may work directly with the original variable~$P$ and replace the Frobenius inner product by $\langle X,Y\rangle_S:=\Tr(XSYS)$.
This transformation is only a device for the analysis.
In actual computations one may solve the generalized eigenvalue problems directly.
For clarity of exposition,
we present the analysis in the orthonormal setting $S=I_{N_b}$.
\end{remark}

We next state Assumptions~\ref{ass:regularity}--\ref{ass:retraction} for the convergence analysis,
following the framework of~\cite{CKL21} with the additional requirement of spectral separation between occupied clusters.

\begin{assumption}[Regularity and nondegeneracy]
\label{ass:regularity}
We fix a projector $P_*\in\mathcal{M}_N$ that is a nondegenerate local minimizer of~\eqref{eq:min_problem}:
there exists $\eta_0>0$ such that
\[
    E(P)\ge E(P_*)+\eta_0\|P-P_*\|_F^2
\]
for all $P\in\mathcal{M}_N$ sufficiently close to $P_*$.
\end{assumption}

\begin{assumption}[Spectral gap and cluster separation]
\label{ass:spectral}
Let $H_*:=H(P_*)$ with eigenvalues $\epsilon_1\le\cdots\le\epsilon_{N_b}$ and corresponding orthonormal eigenvectors $\phi_1,\ldots,\phi_{N_b} \in \mathbb{R}^{N_b}$.
At the ground-state solution,
the occupied projector is given by the lowest $N$ eigenstates.
We assume a positive gap to the remaining spectrum,
\[
    P_*=\sum_{i=1}^N\phi_i\phi_i^T,\qquad
    \nu:=\epsilon_{N+1}-\epsilon_N>0 .
\]
Let $\mathbb{O}=\{1,\ldots,N\}$ be the occupied index set.
It is partitioned into $M$ disjoint clusters denoted by $\mathbb{I}_1,\ldots,\mathbb{I}_M$.
For each cluster~$m$ there exists a contour $\mathcal{C}_m$ in the complex plane that encloses exactly the eigenvalues $\{\epsilon_i\mid i\in \mathbb{I}_m\}$ and no other eigenvalues of $H_*$.
\end{assumption}

For $P$ sufficiently close to $P_*$,
let $\psi_1(P),\ldots,\psi_{N_b}(P)$ be orthonormal eigenvectors of $H(P)$ ordered by increasing eigenvalue.
The occupied spectral projector map is
\begin{equation}
    \Phi(P):=\sum_{i=1}^N\psi_i(P)\psi_i(P)^T.
    \label{eq:occupied_map}
\end{equation}
Although the eigenvectors within a repeated eigenspace need not be unique,
their projector is unique.
The positive gap at the boundary of the occupied spectrum makes $\Phi$ continuously differentiable near $P_*$.
The simplest SCF iteration,
known as plain SCF iteration,
takes the form $P^{k+1}=\Phi(P^k)$,
and the solution satisfies $P_*=\Phi(P_*)$.

We also recall the tangent-space notation used to describe the first-order condition and the retraction assumption.
For $P\in\mathcal{M}_N$,
define $Q:=I_{N_b}-P$.
The tangent space at $P$ of $\mathcal{M}_N$ is
\begin{align*}
    T_P\mathcal{M}_N
    &=\{X\in\mathcal{H}\mid PXP=0,\ QXQ=0\},
\end{align*}
and the orthogonal projector from $\mathcal{H}$ onto $T_P\mathcal{M}_N$ in the sense of $\langle\cdot,\cdot\rangle_{F}$ is
\begin{align*}
    \Pi_P(Z)
    & =PZQ+QZP=[P,[P,Z]],\qquad Z\in\mathcal{H}.
\end{align*}
Tangent vectors thus have only occupied--virtual blocks in the orthogonal decomposition $\mathbb R^{N_b}=\Ran(P)\oplus\Ran(Q)$,
where $\Ran(\cdot)$ denotes the image of the operator and $\oplus$ represents the orthogonal direct sum.
In matrix coordinates,
choose orthonormal bases $U$ and $W$ of $\Ran(P)$ and $\Ran(Q)$,
respectively.
A tangent vector has the form
\begin{equation}
    [U,W]^TX[U,W]
    =\begin{pmatrix}0&C^T\\ C&0\end{pmatrix},
    \qquad C\in\mathbb R^{(N_b-N)\times N}.
    \label{eq:tangent_coordinates}
\end{equation}
The columns of $C$ describe rotations of the occupied states into their complement.
Rotations within the occupied subspace do not change $P$.
The tangent projection $\Pi_P$ therefore retains the off-diagonal blocks and sets the diagonal blocks to zero.
We shall use retractions whose first-order behavior is governed by $\Pi_P(\cdot)$.

\begin{assumption}[Retraction]
\label{ass:retraction}
Let $R:\mathcal{H}\to\mathcal{H}$ be a retraction which is twice continuously differentiable in a neighborhood of~$P_*$,
and it satisfies,
for every $P\in\mathcal{M}_N$ sufficiently close to~$P_*$ and every sufficiently small $X\in\mathcal{H}$,
    \begin{equation*}
    R(P+X)\in\mathcal{M}_N,\qquad
    R(P+X)=P+\Pi_P(X)+\mathcal{O}(\|X\|_F^2).
    \end{equation*}
\end{assumption}

\par In fact,
Assumption~\ref{ass:retraction} is satisfied,
in particular,
by the retraction based on rounding the eigenvalues of $P+X$ to $0$ or $1$ (see~\cite{CKL21}),
as well as by the exponential map and the QR-based retraction on the Grassmann manifold~\cite{AMS08}.
At a stationary point,
$\mathrm dE(P_*)[X]=0$ for every tangent direction $X$.
Equivalently,
the projected gradient vanishes,
so
\begin{equation}
    \Pi_{P_*}(H_*) = 0,
    \qquad\text{equivalently,}\qquad
    [H_*,P_*]=0.
    \label{eq:first_order}
\end{equation}

The second variation of $E$ along the manifold combines the response of the Hamiltonian with the curvature of the projector constraint.
Let $\mathbb V:=\{N+1,\ldots,N_b\}$ be the virtual index set.
Following the notation in~\cite[Section~2.2]{CKL21},
we introduce two operators on $T_{P_*}\mathcal M_N$
\begin{equation}
    K_*X:=(\Pi_{P_*}\nabla^2E(P_*)\Pi_{P_*})[X],
    \qquad \Omega_*X:=-[P_*,[H_*,X]].
    \label{eq:projected_hessian}
\end{equation}
In the eigenbasis of $H_*$,
every tangent vector $X\in T_{P_*}\mathcal{M}_N$ has the representation
\begin{equation*}
    X = \sum_{i\in\mathbb{O}}\sum_{a\in\mathbb{V}}
    \big(X_{ia}\,\phi_i\phi_a^T + X_{ai}\,\phi_a\phi_i^T\big),
\end{equation*}
where $X_{ia} = \phi_i^TX\phi_a$ and $X_{ai}=X_{ia}$ by symmetry.
For every $X \in T_{P_*}\mathcal{M}_N$,
it holds
\begin{equation}
    (\Omega_*X)_{ia}=(\epsilon_a-\epsilon_i)X_{ia} \qquad
    \forall \ i\in\mathbb{O},\ a\in\mathbb{V}.
    \label{eq:omega_diagonal}
\end{equation}
Under Assumption~\ref{ass:spectral},
all differences $\epsilon_a-\epsilon_i\ge\nu>0$,
so $\Omega_*$ is positive definite and invertible on $T_{P_*}\mathcal{M}_N$,
with inverse
\begin{equation}
    (\Omega_*^{-1}X)_{ia}
    =\frac{1}{\epsilon_a-\epsilon_i}\,X_{ia}
    \qquad \forall \ i\in\mathbb{O},\ a\in\mathbb{V}.
    \label{eq:omega_inv}
\end{equation}
The positivity of $\Omega_*$ allows us to use the curvature-weighted inner product
\begin{align}
    \label{eq:omega_inner_product}
    \begin{aligned}
        \langle X,Y\rangle_{\Omega_*} &:=\langle \Omega_*X,Y\rangle_F \\ &=\sum_{i\in\mathbb{O}}\sum_{a\in\mathbb{V}}
    (\epsilon_a-\epsilon_i)\,(X_{ia}\,Y_{ia}+X_{ai}\,Y_{ai})
    \qquad \forall\ X,Y\in T_{P_*}\mathcal{M}_N,
    \end{aligned}   
\end{align}
with associated norm $\|X\|_{\Omega_*}^2:=\langle X,X\rangle_{\Omega_*}$.
To express the second variation of $E$ on $\mathcal M_N$,
let $\gamma(t)\in\mathcal M_N$ satisfy $\gamma(0)=P_*$ and $\dot\gamma(0)=X$.
At a stationary point,
with the chain rule and the projector constraint,
we have (see~\cite[Section~2.2]{CKL21})
\[
    \left.\frac{\mathrm d^2}{\mathrm dt^2}E(\gamma(t))\right|_{t=0}
    =\langle X,(\Omega_*+K_*)X\rangle_F.
\]
Thus $\Omega_*+K_*$ is the Hessian of $E$ restricted to $\mathcal M_N$ at $P_*$.
Assumption~\ref{ass:regularity} implies that this second variation is positive in every nonzero tangent direction,
so there exists $\eta>0$ such that
\begin{equation}
    \langle X,(\Omega_*+K_*)X\rangle_F
    \ge \eta\|X\|_F^2
    \qquad \forall \ 
    X\in T_{P_*}\mathcal{M}_N .
    \label{eq:second_order}
\end{equation}

\subsection{Cluster-wise spectral decomposition}
\label{subsec:cluster_decomposition}
\par We present the cluster-wise spectral decomposition in this subsection.
At $P=P_*$,
the occupied partition groups the columns of $C$ in~\eqref{eq:tangent_coordinates},
using the eigenvectors of $H_*$ as the bases $U$ and $W$.
For cluster $m$,
the associated tangent block is
\begin{equation}
    V_m:=\operatorname{span}\{
       \phi_i\phi_a^T+\phi_a\phi_i^T
       \mid i\in\mathbb I_m,\ a\in\mathbb V\}.
    \label{eq:cluster_tangent_space}
\end{equation}
The orthogonal projection $\mathcal P_m:T_{P_*}\mathcal M_N\to V_m$ retains columns for the m-th cluster and sets other columns to zero.
In the original matrix coordinates,
it is given by
\begin{equation}
    \mathcal{P}_mX
    :=\sum_{i\in \mathbb{I}_m}\sum_{a\in \mathbb{V}}
    \big(X_{ia}\,\phi_i\phi_a^T+X_{ai}\,\phi_a\phi_i^T\big)
    \qquad \forall \ X\in T_{P_*}\mathcal{M}_N.
    \label{eq:cluster_projection}
\end{equation}
Since each occupied index belongs to exactly one cluster,
we have $\mathcal{P}_m^2=\mathcal{P}_m$,
$\mathcal{P}_m\mathcal{P}_n=0$ for $m\ne n$,
and $\sum_{m=1}^M\mathcal{P}_m=\Id_T$,
where $\Id_T$ is the identity operator on $T_{P_*}\mathcal{M}_N$.

\par Let $\mathcal C_m$ be a positively oriented closed contour.
For a symmetric matrix $A$ whose spectrum does not intersect $\mathcal{C}_m$,
the spectral projector associated with the part of the spectrum enclosed by $\mathcal{C}_m$ is represented by the Cauchy contour
\begin{equation}
    \mathcal{R}_m(A)
    :=\frac{1}{2\pi i}\oint_{\mathcal{C}_m}(zI-A)^{-1}\,\mathrm{d}z,
    \label{eq:spectral_projector}
\end{equation}
where $I$ denotes the identity matrix of the same size as~$A$.
The contour $\mathcal{C}_m$ encloses the eigenvalues in the $m$-th cluster and excludes the remaining spectrum,
as illustrated in Figure~\ref{fig:cluster_contour}.
Denoting the orthonormal eigenpairs of $A$ by $(\lambda_j,u_j)$,
we have $\mathcal R_m(A)=\sum_{j \in \mathbb{I}_m}u_ju_j^T$.
\begin{figure}[htbp]
\centering
\begin{tikzpicture}[scale=0.95]
    \draw[->] (-5.4,0) -- (4.7,0) node[below] {$\operatorname{Re}z$};
    \draw[->] (0,-1.35) -- (0,1.5) node[left] {$\operatorname{Im}z$};
    \draw[thick, black] (-0.35,0) ellipse [x radius=1.55, y radius=0.85];
    \node[black] at (1.35,0.95) {$\mathcal{C}_m$};
    \foreach \x/\lab in {
        -4.45/{\epsilon_1},
        -3.55/{\epsilon_2},
        -2.20/{\epsilon_{i_1-1}},
        -1.45/{\epsilon_{i_1}},
        -0.95/{\epsilon_{i_2}},
        0.80/{\epsilon_{i_{|\mathbb{I}_m|}}},
        1.85/{\epsilon_{i_{|\mathbb{I}_m|}+1}},
        3.25/{\epsilon_{N_b}}}
    {
        \fill (\x,0) circle (1.8pt);
        \node[below=4pt] at (\x,0) {$\lab$};
    }
    \node at (-0.35,-1.12) {$\{\epsilon_i:\ i\in\mathbb{I}_m\}$};
\end{tikzpicture}
\caption{Contour representation of the cluster projector $\mathcal{R}_m$.}
\label{fig:cluster_contour}
\end{figure}
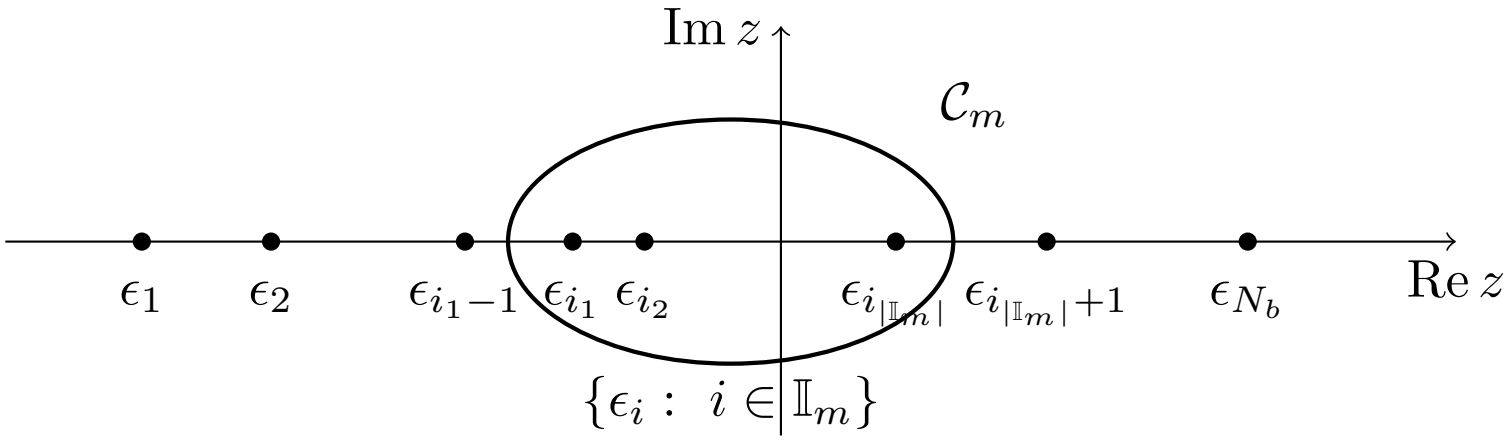 Note that the rank of $\mathcal{R}_m(A)$ equals the total algebraic multiplicity of
the eigenvalues of $A$ enclosed by~$\mathcal{C}_m$.

\section{Cluster-wise SCF algorithm}
\label{sec:algorithm}

The damped SCF iteration updates the occupied subspace as a whole with one step size and therefore does not distinguish local spectral scales.
When the occupied spectrum admits separated clusters,
sequential cluster updates can adapt to this structure and may reduce the cost of the eigensolves.
This motivates the cluster-wise algorithm below and leads to the block Gauss--Seidel-type interpretation used in the convergence analysis.

\par To present the algorithm,
we first introduce the objects that identify the current occupied cluster and its updated counterpart.
In this algorithm,
a cluster step compares the part of the current occupied subspace assigned to that cluster with the corresponding spectral subspace of the Hamiltonian.
Given $P^k=U^k(U^k)^T$ with $(U^k)^TU^k=I_N$,
one forms the $N\times N$ Rayleigh--Ritz matrix $H_{\mathrm{occ}}^k:=(U^k)^TH(P^k)U^k$ with its eigenvectors divide the current occupied space into clusters.
The corresponding old cluster projector and the new cluster projector from the full Hamiltonian are
\begin{align*}
    P_{m,\mathrm{old}}(P^k)
    &=U^k\mathcal R_m(H_{\mathrm{occ}}^k)(U^k)^T,\\
    P_{m,\mathrm{new}}(P^k)
    &=\mathcal R_m(H(P^k)).
\end{align*}
The first projector has its range within $\Ran(P^k)$,
while the second selects the corresponding eigenspace of $H(P^k)$ and supplies directions that can change the current occupied space.
By the spectral decomposition of $H_{\mathrm{occ}}^k$ and the partition of contours,
we have
\[
    \sum_{m=1}^M P_{m,\mathrm{old}}(P^k)=P^k.
\]
Using the $N\times N$ compression $H_{\mathrm{occ}}^k$ avoids the artificial zero eigenvalues that $P^kH(P^k)P^k$ has on the complementary subspace.

\par Now we are in the position to describe the cluster-wise SCF algorithm in Algorithm~\ref{alg:variable_cluster}.
Algorithm~\ref{alg:variable_cluster} moves along the tangent part of $P_{m,\mathrm{new}}-P_{m,\mathrm{old}}$,
then retracts to a rank-$N$ projector.
A retraction restores the projector constraint after the tangent step.
In each outer iteration the clusters $m=1,\ldots,M$ are swept sequentially,
and each substep replaces the $m$-th cluster subspace using the most recently updated density matrix from the previous substeps.
Since different occupied clusters may have different local spectral scales,
the algorithm allows the damping parameter to depend on the cluster being updated.
For $M=1$,
the old cluster is $P^k$ and the new cluster is the full occupied projector $\Phi(P^k)$,
so the method reduces to the damped SCF iteration.

\begin{algorithm}
\caption{Cluster-wise SCF algorithm}
\label{alg:variable_cluster}
\begin{algorithmic}[1]
\REQUIRE $P^{0}\in\mathcal{M}_{N}$, step sizes $\beta_1,\ldots,\beta_M > 0$,
         cluster partition $\{\mathbb{I}_m\}_{m=1}^M$
\STATE $k\leftarrow0$
\WHILE{not converged}
    \STATE $\tilde{P}^{(0)} \leftarrow P^k$
    \FOR{$m = 1, \dots, M$}
        \STATE Compute $\tilde{H} \leftarrow H(\tilde{P}^{(m-1)})$
        \STATE Choose $\tilde U$ with orthonormal columns spanning
               $\Ran(\tilde P^{(m-1)})$
        \STATE $H_{\mathrm{occ}} \leftarrow \tilde U^T\tilde H\tilde U$
        \STATE $P_{m,\mathrm{old}} \leftarrow
               \tilde U\,\mathcal{R}_m(H_{\mathrm{occ}})\,\tilde U^T$
        \STATE $P_{m,\mathrm{new}} \leftarrow
               \mathcal{R}_m(\tilde{H})$
        \STATE $\tilde{P}^{(m)} \leftarrow R\!~\big(\tilde{P}^{(m-1)}
               + \beta_m\,\Pi_{\tilde{P}^{(m-1)}}
               (P_{m,\mathrm{new}} - P_{m,\mathrm{old}})\big)$
    \ENDFOR
    \STATE $P^{k+1} \leftarrow \tilde{P}^{(M)}$
    \STATE $k\leftarrow k+1$
\ENDWHILE
\end{algorithmic}
\end{algorithm}

\begin{remark}[Local well-definedness]
\label{rem:local_well_defined}
The contours in Assumption~\ref{ass:spectral} are fixed at the reference solution~$P_*$.
Since $H(P)$ depends continuously on~$P$,
and since,
after choosing a local smooth frame for $\Ran(P)$,
the occupied compression $U^TH(P)U$ is continuous in both $P$ and~$U$,
standard spectral perturbation theory for Riesz projectors implies that the same contours separate the corresponding spectral groups for all $P$ in a sufficiently small neighborhood of~$P_*$.
After shrinking this neighborhood if necessary,
$P_{m,\mathrm{old}}(P)$ and $P_{m,\mathrm{new}}(P)$ are therefore well-defined projectors of rank $|\mathbb{I}_m|$ for every cluster.
This is the local regime considered in the convergence analysis below.
\end{remark}

\begin{remark}[Implementation considerations]
In practice,
the contours $\mathcal{C}_m$'s may be chosen using approximate spectral information from a preliminary eigensolve or a coarse discretization.
Based on this information,
the cluster subspaces can be computed by contour quadrature.
Alternatively,
when the corresponding index ranges are known,
they can be obtained directly by target eigensolvers.
Since each cluster step requires a Hamiltonian update,
the proposed method is most attractive when the savings from smaller cluster eigensolves outweigh this additional cost.
\end{remark}

\section{Convergence analysis}
\label{sec:convergence}

In this section,
we will analyze the local convergence of the cluster-wise SCF algorithm.
We first compute the linearized action of one cluster update and then use it to give a rigorous convergence analysis for our method.
Finally,
we further discuss the relationship between convergence rate and eigenvalue gaps,
and the choice of the optimal parameter $\beta_m$.

\subsection{Analysis of the single-cluster update}

One outer sweep composes the cluster maps for $m=1,\ldots,M$ in sequence.
Its linearization therefore follows from the linearized action of each cluster step.
According to Algorithm~\ref{alg:variable_cluster},
for each $m$,
let $f_m$ be the mapping on $\mathcal{M}_N$ defined by
\begin{equation*}
    f_m(P) := R \!\left( P + \beta_m \Pi_{P}
    \big( P_{m,\mathrm{new}}(P) - P_{m,\mathrm{old}}(P) \big) \right).
\end{equation*}
Since $P_*$ satisfies the first-order condition~\eqref{eq:first_order},
we have $P_{m,\mathrm{new}}(P_*)=P_{m,\mathrm{old}}(P_*)$ for every~$m$,
so $P_*$ is a fixed point of $f_m$.

For the occupied spectral projector map $\Phi$,
one has $\mathrm{d}\Phi(P_*)=-\Omega_*^{-1}K_*$ on $T_{P_*}\mathcal{M}_N$.
Hence the SCF fixed-point residual $P-\Phi(P)$ has the Jacobian
\begin{equation}
    J_*=\Id_T+\Omega_*^{-1}K_*
    \label{eq:scf_jacobian}
\end{equation}
on the tangent space $T_{P_*}\mathcal{M}_N$.
The derivative of the damped SCF map is therefore $\Id_T-\beta J_*$~\cite[Theorem~3.4]{CKL21}.
Although $J_*$ need not be symmetric in the Frobenius inner product,
it is self-adjoint and positive definite in the weighted inner product \eqref{eq:omega_inner_product},
as proved in Lemma~\ref{lem:self_adjoint}.

\begin{theorem}[Derivative of the single-cluster map]
\label{thm:single_cluster_derivative}
Under Assumptions~\ref{ass:regularity}--\ref{ass:retraction},
the Fr\'echet derivative of $f_m$ at $P_*$,
acting on $T_{P_*}\mathcal{M}_N$,
is given by
\begin{equation*}
    \mathrm{d}f_m(P_*) = \Id_T - \beta_m\mathcal{P}_m J_*,
\end{equation*}
where $J_*$ is the SCF residual Jacobian defined in~\eqref{eq:scf_jacobian} and $\mathcal{P}_m$ is the cluster projection~\eqref{eq:cluster_projection}.
\end{theorem}

\begin{proof}
Let $X\in T_{P_*}\mathcal{M}_N$ and let $\gamma:(-\delta,\delta)\to \mathcal{M}_N$ be a smooth path with $\gamma(0)=P_*$ and $\dot\gamma(0)=X$.
By Assumption~\ref{ass:retraction},
the retraction satisfies $R(P_*+tW)=P_*+t\,\Pi_{P_*}(W)+\mathcal{O}(t^2)$ for any~$W$.
Since $P_{m,\mathrm{new}}(P_*) =P_{m,\mathrm{old}}(P_*)$ at the fixed point,
the leading term of $f_m(\gamma(t))-P_*$ at $t=0$ reduces to
\begin{equation}
    \mathrm{d}f_m(P_*)[X]
    = X + \beta_m\Pi_{P_*}\!\left(
    \mathrm{d}P_{m,\mathrm{new}}(P_*)[X]
    - \mathrm{d}P_{m,\mathrm{old}}(P_*)[X]
    \right).
    \label{eq:dfm_expand}
\end{equation}

We analyze the derivative of $f_m$ at $P_*$ first. 
By the Cauchy contour~\eqref{eq:spectral_projector},
$P_{m,\mathrm{new}}(P)=\mathcal{R}_m(H(P))$.
Along the path $\gamma(t)$,
write $H=H(\gamma(t))$ and $\Delta H:=H-H_*$.
The resolvent identity gives
\begin{align*}
    (zI_{N_b}-H)^{-1}-(zI_{N_b}-H_*)^{-1}
    &=(zI_{N_b}-H_*)^{-1}\Delta H(zI_{N_b}-H)^{-1}\\
    &=(zI_{N_b}-H_*)^{-1}\Delta H(zI_{N_b}-H_*)^{-1}
      +\mathcal{O}(\|\Delta H\|_F^2),
\end{align*}
This expansion is uniform for $z\in\mathcal{C}_m$ because both resolvents remain uniformly bounded there for sufficiently small~$t$.
Differentiating inside the contour integral gives
\begin{equation*}
    \mathrm{d}P_{m,\mathrm{new}}(P_*)[X]
    = \frac{1}{2\pi i}\oint_{\mathcal{C}_m}
    (zI_{N_b}-H_*)^{-1}\,\nabla^2 E(P_*)[X]\,(zI_{N_b}-H_*)^{-1}
    \,\mathrm{d}z.
\end{equation*}
Expanding in the eigenbasis $\{(\epsilon_p,\phi_p)\}_{p=1}^{N_b}$ of $H_*$,
the $(p,q)$ matrix element of the integrand is $(z-\epsilon_p)^{-1}(\nabla^2 E(P_*)[X])_{pq}(z-\epsilon_q)^{-1}$.
The contour $\mathcal{C}_m$ encloses exactly the eigenvalues $\{\epsilon_i:i\in\mathbb{I}_m\}$.
By the residue theorem,
the contour integral is nonzero only when exactly one of $\epsilon_p,\epsilon_q$ lies inside $\mathcal{C}_m$.
Thus,
for $i\in\mathbb{I}_m$ and $a\notin\mathbb{I}_m$,
\begin{equation}
    \frac{1}{2\pi i}\oint_{\mathcal{C}_m}
    \frac{1}{(z-\epsilon_i)(z-\epsilon_a)}\,\mathrm{d}z
    = \frac{1}{\epsilon_i-\epsilon_a},
    \label{eq:residue_new}
\end{equation}
since the pole $z=\epsilon_i$ is inside and $z=\epsilon_a$ is outside $\mathcal{C}_m$.

Now we project onto the tangent space.
The projector $\Pi_{P_*}$ retains only the occupied--virtual blocks with $i\in\mathbb{O}$ and $a\in\mathbb{V}$.
Among the nonzero contributions from~\eqref{eq:residue_new},
those with both indices occupied (i.e.,
$i\in\mathbb{I}_m$ and $a\in\mathbb{I}_n$ for $n\ne m$) or both virtual are annihilated by $\Pi_{P_*}$.
The surviving terms have $i\in\mathbb{I}_m$ and $a\in\mathbb{V}$:
\begin{align*}
    \big(\Pi_{P_*}\mathrm{d}P_{m,\mathrm{new}}(P_*)[X]\big)_{ia}
    &= \frac{(\Pi_{P_*}\nabla^2 E(P_*)\Pi_{P_*}[X])_{ia}}{\epsilon_i-\epsilon_a}
    = \frac{(K_*X)_{ia}}{\epsilon_i-\epsilon_a}\\
    &= -\frac{(K_*X)_{ia}}{\epsilon_a-\epsilon_i}
    = -(\Omega_*^{-1}K_*X)_{ia},
\end{align*}
where we used the definition~\eqref{eq:projected_hessian} of $K_*$ and the inverse curvature~\eqref{eq:omega_inv}.
Since these components are nonzero only for $i\in\mathbb{I}_m$,
the cluster projection $\mathcal{P}_m$ exactly captures them:
\begin{equation}
    \Pi_{P_*}\,\mathrm{d}P_{m,\mathrm{new}}(P_*)[X]
    = -\mathcal{P}_m(\Omega_*^{-1}K_*X).
    \label{eq:dPnew}
\end{equation}

Then we compute the derivative of $P_{m,\mathrm{old}}$. 
Along the path $\gamma(t)$,
choose a smooth orthonormal frame $Y(t)=(y_1(t),\ldots,y_N(t))$ of $\Ran(\gamma(t))$ satisfying $Y(0)=(\phi_1,\ldots,\phi_N)$ and $Y(0)^T\dot Y(0)=0$.
Differentiating $\gamma(t)=Y(t)Y(t)^T$ and multiplying by $Y(0)$ gives $\dot Y(0)=XY(0)$,
since $Y(0)^T\dot Y(0)=0$.
The tangent-space representation of $X$ therefore yields $\dot y_i(0)=\sum_{a\in\mathbb V}X_{ai}\phi_a$ for $i\in\mathbb O$.
Let $B(t):=Y(t)^TH(\gamma(t))Y(t)$ be the occupied-space Hamiltonian.
Then
\begin{align*}
    P_{m,\mathrm{old}}(\gamma(t))
    =Y(t)\mathcal{R}_m(B(t))Y(t)^T,
    \qquad
    \mathcal{R}_m(B(0))
    =\sum_{i\in\mathbb{I}_m}e_ie_i^T.
\end{align*}
Here $e_i$ is the $i$-th coordinate vector in $\mathbb R^N$.
The product rule gives
\begin{align*}
    \mathrm dP_{m,\mathrm{old}}(P_*)[X]
    &=\dot Y(0)\mathcal{R}_m(B(0))Y(0)^T+Y(0)\mathcal{R}_m(B(0))\dot Y(0)^T\\
    &\quad+Y(0)\,\mathrm d\mathcal R_m(B(0))[\dot B(0)]\,Y(0)^T.
\end{align*}
The last term acts entirely within $\Ran(P_*)$,
so its tangent projection is zero.
The other two terms describe the rotation of the current cluster into the virtual space.
Hence
\begin{align}
    \Pi_{P_*}\,\mathrm{d}P_{m,\mathrm{old}}(P_*)[X]
    &=\Pi_{P_*}\Big(
      \dot Y(0)\mathcal{R}_m(B(0))Y(0)^T
      +Y(0)\mathcal{R}_m(B(0))\dot Y(0)^T\Big) \notag\\
    &=
    \sum_{i\in\mathbb{I}_m}\sum_{a\in\mathbb{V}}
    X_{ai}(\phi_a\phi_i^T+\phi_i\phi_a^T)=\mathcal{P}_mX.
    \label{eq:dPold}
\end{align}
Substituting \eqref{eq:dPnew} and~\eqref{eq:dPold} into~\eqref{eq:dfm_expand},
we obtain
\begin{align*}
    \mathrm{d}f_m(P_*)[X]
    &= X + \beta_m\big(-\mathcal{P}_m(\Omega_*^{-1}K_*X)
       - \mathcal{P}_m X\big)\\
    &= X - \beta_m\,\mathcal{P}_m\big(\Id_T + \Omega_*^{-1}K_*\big)X
    = \big(\Id_T - \beta_m\,\mathcal{P}_m J_*\big)X.
\end{align*}
\end{proof}

\par Next we analyze the composite mapping $F:=f_M\circ\cdots\circ f_1:\mathcal{M}_N\to\mathcal{M}_N$.
For the cluster-wise SCF algorithm,
Theorem~\ref{thm:single_cluster_derivative} applied to each cluster step and the chain rule give
\begin{align*}
    \mathrm{d}F(P_*)
    = \big(\Id_T-\beta_M\,\mathcal{P}_M J_*\big)\cdots
      \big(\Id_T-\beta_1\,\mathcal{P}_1 J_*\big).
\end{align*}

\subsection{Main result}
\label{subsec:main_convergence}

In this subsection,
we first state the main convergence result of this paper and then give a rigorous convergence analysis for Algorithm~\ref{alg:variable_cluster}.
The main difficulty is that the cluster derivatives generally do not commute,
and their ordered product is not self-adjoint.
Its spectral radius therefore cannot be estimated directly from the individual cluster updates.
To address this issue,
we reformulate the linearized iteration as a block Gauss--Seidel-type splitting and establish its $P$-regularity in the $\Omega_*$-weighted inner product.
Finally,
we get that the convergence of Algorithm~\ref{alg:variable_cluster} is guaranteed by step-size conditions involving only the diagonal cluster blocks of $J_*$,
which are introduced in the proof of Theorem~\ref{thm:main_convergence}.

\begin{theorem}[Local convergence of the cluster-wise SCF algorithm]
\label{thm:main_convergence}
Under Assumptions~\ref{ass:regularity}--\ref{ass:retraction},
if the step sizes in Algorithm~\ref{alg:variable_cluster} satisfy
\begin{equation}
    0 < \beta_m <
    \frac{2}{\lambda_{\max}\!\left(
    (\mathcal{P}_m J_*\mathcal{P}_m)|_{V_m}\right)},
    \qquad m=1,\ldots,M,
    \label{eq:beta_m_condition}
\end{equation}
then the spectral radius of the Jacobian $\mathrm{d}F(P_*)$ satisfies $\rho(\mathrm{d}F(P_*))<1$.
Consequently,
for $P^0\in\mathcal{M}_N$ sufficiently close to $P_*$,
Algorithm~\ref{alg:variable_cluster} converges linearly to~$P_*$.
More precisely, 
for every $q$ with $\rho(\mathrm dF(P_*))<q<1$,
there exists a constant $C\ge0$ such that every
$P^0\in\mathcal M_N$ close enough to $P_*$ satisfies
\[
    \|P^k-P_*\|_F\le Cq^k\|P^0-P_*\|_F,
    \qquad k\ge0.
\]
Since $\rho(\mathrm dF(P_*))$ is determined by the cluster partition and step sizes,
the convergence rate $q$ and the constant $C$ depend on these choices.
No positive intra-cluster gap defined in Remark~\ref{rem:gaps} is required.
\end{theorem}

To prove Theorem~\ref{thm:main_convergence},
we first introduce two auxiliary lemmas.
For convenience of theoretical analysis,
we decompose $J_*$ with respect to the cluster partition:
$J_* = L + D + U$,
where the block-diagonal,
strictly lower-triangular,
and strictly upper-triangular parts are
\begin{align*}
    D := \sum_{m=1}^M \mathcal{P}_m J_* \mathcal{P}_m, \quad
    L := \sum_{m>n} \mathcal{P}_m J_* \mathcal{P}_n, \quad
    U := \sum_{m<n} \mathcal{P}_m J_* \mathcal{P}_n.
\end{align*}

\par The first lemma states the symmetry properties needed for the splitting argument.
In particular,
it identifies the adjoint of the lower-triangular block in the curvature-weighted inner product.
The weighted inner product can be understood as the coordinate change $X\mapsto\Omega_*^{1/2}X$.
In these coordinates,
$J_*$ becomes the symmetric operator
\[
    \Omega_*^{1/2}J_*\Omega_*^{-1/2}
    =\Id_T+\Omega_*^{-1/2}K_*\Omega_*^{-1/2},
\]
whose positivity follows from the constrained Hessian condition \eqref{eq:second_order}.
This permits the use of symmetric positive definite splitting theory in the weighted coordinates.
\begin{lemma}[Self-adjointness]
\label{lem:self_adjoint}
In the inner product $\langle\cdot,\cdot\rangle_{\Omega_*}$ defined by~\eqref{eq:omega_inner_product},
it holds that
\begin{enumerate}
\item[\textup{(i)}] The operator $J_*=\Id_T+\Omega_*^{-1}K_*$ is self-adjoint and positive definite.
\item[\textup{(ii)}] Each cluster projection $\mathcal{P}_m$ is self-adjoint.
\item[\textup{(iii)}] The operators $L$ and $U$ are adjoint to each other:
$L^{\dagger_{\Omega_*}}=U$,
\end{enumerate}
while $\dagger_{\Omega_*}$ denotes the adjoint with respect to $\langle\cdot,\cdot\rangle_{\Omega_*}$.
\end{lemma}

\begin{proof}
(i)\; For $X,Y\in T_{P_*}\mathcal{M}_N$,
expanding the definition $\langle X,Y\rangle_{\Omega_*}=\langle\Omega_*X,Y\rangle_F$ gives
\begin{align*}
    \langle X,J_*Y\rangle_{\Omega_*}
    = \langle \Omega_*X,Y\rangle_F + \langle \Omega_*X,\Omega_*^{-1}K_*Y
      \rangle_F 
    = \langle \Omega_*X,Y\rangle_F + \langle X,K_*Y\rangle_F.
\end{align*}
Since $\Omega_*$ and $K_*$ are symmetric on $T_{P_*}\mathcal{M}_N$,
we get
\begin{align*}
    \langle \Omega_*X,Y\rangle_F + \langle X,K_*Y\rangle_F
     = \langle \Omega_*(\Id_T+\Omega_*^{-1}K_*)X,Y\rangle_F = \langle J_*X,Y\rangle_{\Omega_*}.
\end{align*}
Following from~\eqref{eq:second_order},
we get $\langle X,J_*X\rangle_{\Omega_*} =\langle X,(\Omega_*+K_*)X\rangle_F\ge\eta\|X\|_F^2>0$ for $X\ne 0$,
which means that the operator $J_*$ is positive definite.

\smallskip\noindent
(ii)\; In the eigenbasis,
$\Omega_*$ acts by the factor $(\epsilon_a-\epsilon_i)$ on the $(i,a)$ component,
and $\mathcal{P}_m$ selects the components with $i\in\mathbb{I}_m$ while leaving the virtual index~$a$ unrestricted.
Since these are both diagonal in the same basis,
they commute:
$\Omega_*\mathcal{P}_m=\mathcal{P}_m\Omega_*$.
Therefore $\langle X,\mathcal{P}_mY\rangle_{\Omega_*} =\langle \Omega_*X,\mathcal{P}_mY\rangle_F =\langle \mathcal{P}_m\Omega_*X,Y\rangle_F =\langle \Omega_*\mathcal{P}_mX,Y\rangle_F =\langle \mathcal{P}_mX,Y\rangle_{\Omega_*}$.

\smallskip\noindent
(iii)\; From~(i) and~(ii),
for any $m,n$,
$(\mathcal{P}_mJ_*\mathcal{P}_n)^{\dagger_{\Omega_*}} =\mathcal{P}_n J_*^{\dagger_{\Omega_*}}\mathcal{P}_m =\mathcal{P}_nJ_*\mathcal{P}_m$.
Summing over $m>n$ gives $L^{\dagger_{\Omega_*}}=U$.
\end{proof}

The following splitting criterion converts a positivity condition into contraction of the linear iteration \cite[p.~123]{Ort90},
adapted to the operator setting with the inner product $\langle\cdot,\cdot\rangle_{\Omega_*}$.
A short proof is included to make its use here self-contained.

\begin{lemma}[$P$-regular splitting]
\label{lem:p_regular}
Let the positive definite,
self-adjoint operator $J_*$ in Lemma~\ref{lem:self_adjoint} have the splitting $J_*=\mathcal M-\mathcal N$ on $T_{P_*}\mathcal{M}_N$,
where $\mathcal{M}$ is invertible.
If $\mathcal{M}^{\dagger_{\Omega_*}}+\mathcal{N}$ is positive definite in $\langle\cdot,\cdot\rangle_{\Omega_*}$,
then $\rho(\mathcal{M}^{-1}\mathcal{N})<1$.
\end{lemma}

\begin{proof}
Set $T:=\mathcal M^{-1}\mathcal N$ and $W:=\mathcal M^{\dagger_{\Omega_*}}+\mathcal N$.
Since $\Id_T-T=\mathcal M^{-1}J_*$,
direct expansion gives
\[
    J_*-T^{\dagger_{\Omega_*}} J_*T
    =(\Id_T-T)^{\dagger_{\Omega_*}} W(\Id_T-T).
\]
The right-hand side is positive definite because $W$ is positive definite and $\Id_T-T$ is invertible.
In the norm $\|X\|_{J_*,\Omega_*}^2:=\langle X,J_*X\rangle_{\Omega_*}$,
this identity gives,
for $X\ne0$,
\[
    \|X\|_{J_*,\Omega_*}^2-\|TX\|_{J_*,\Omega_*}^2
    =\langle(\Id_T-T)X,W(\Id_T-T)X\rangle_{\Omega_*}>0.
\]
By compactness of the unit sphere in this finite-dimensional space,
there exists $0\le p<1$ such that $\|TX\|_{J_*,\Omega_*}\le p\|X\|_{J_*,\Omega_*}$ for all $X$.
Thus $T$ is a strict contraction and $\rho(T)\le p<1$.
\end{proof}

Next we prove the main result.

\begin{proof}[Proof of Theorem~\ref{thm:main_convergence}]
By Theorem~\ref{thm:single_cluster_derivative} and the chain rule,
\begin{align*}
    \mathrm{d}F(P_*)=
    (\Id_T-\beta_M\mathcal{P}_MJ_*)\cdots
    (\Id_T-\beta_1\mathcal{P}_1J_*).
\end{align*}
For an arbitrary $x_0\in T_{P_*}\mathcal M_N$,
define the intermediate tangent vectors by
\begin{align}
    x_m
    &=(\Id_T-\beta_m\mathcal P_mJ_*)x_{m-1},
    \qquad m=1,\ldots,M.
    \label{eq:intermediate_error_recursion}
\end{align}
Thus $x_M=\mathrm dF(P_*)x_0$.
These vectors describe the linearized sweep.
They are auxiliary tangent vectors,
not the errors of the nonlinear iterates.
This distinction allows the exact block identities below to be used only for the derivative.
Since $x_j-x_{j-1}\in V_j$,
the components with $j<m$ already equal those of $x_M$,
while those with $j\ge m$ still equal those of $x_0$.
Hence
\begin{align}
    x_{m-1}
    &=\sum_{j<m}\mathcal P_j x_M+\sum_{j\ge m}\mathcal P_j x_0.
    \label{eq:intermediate_error_expansion}
\end{align}
Moreover,
$\mathcal P_m x_{m-1}=\mathcal P_m x_0$ and $\mathcal P_m x_m=\mathcal P_m x_M$.
Applying $\mathcal{P}_m$ to~\eqref{eq:intermediate_error_recursion} and substituting these two identities together with~\eqref{eq:intermediate_error_expansion} yields
\begin{align*}
    \mathcal P_m x_M&=\mathcal P_m x_0-\beta_m\mathcal P_mJ_*
    \bigg(\sum_{j<m}\mathcal P_jx_M+\sum_{j\ge m}\mathcal P_jx_0\bigg).
\end{align*}
After dividing the $m$-th equation by~$\beta_m$ and summing over $m=1,\ldots,M$,
the lower-triangular terms are collected on the left-hand side and the diagonal and upper-triangular terms on the right-hand side.
With $\mathcal{B}^{-1}:=\sum_{m=1}^M\frac{1}{\beta_m}\mathcal{P}_m$,
we obtain
\begin{align*}
    (\mathcal B^{-1}+L)x_M&=(\mathcal B^{-1}-D-U)x_0,
\end{align*}
which defines an operator splitting $J_*=\mathcal{M}-\mathcal{N}$ with
\begin{align}
    \mathcal{M}:=\mathcal{B}^{-1}+L,\qquad
    \mathcal{N}:=\mathcal{B}^{-1}-D-U.
    \label{eq:splitting}
\end{align}
Note that $\mathcal{M}-\mathcal{N} =L+D+U=J_*$,
confirming the splitting is consistent.
Moreover,
$\mathcal{M}$ is invertible because it is block lower triangular with diagonal blocks $\beta_m^{-1}\Id_{V_m}$.
Since $x_M=\mathrm dF(P_*)x_0$ and $x_0$ is arbitrary,
we obtain
\[
    \mathrm dF(P_*)=\mathcal M^{-1}\mathcal N
    =(\mathcal B^{-1}+L)^{-1}(\mathcal B^{-1}-D-U).
\]

We apply Lemma~\ref{lem:p_regular} in the inner product $\langle\cdot,\cdot\rangle_{\Omega_*}$.
By Lemma~\ref{lem:self_adjoint},
$J_*$ is self-adjoint and positive definite in this inner product.
Moreover,
the adjoint of $\mathcal{M}$ is $\mathcal{M}^{\dagger_{\Omega_*}} = \mathcal{B}^{-1} + L^{\dagger_{\Omega_*}} = \mathcal{B}^{-1} + U$,
where $\mathcal{B}^{-1}$ is self-adjoint because it is a real linear combination of the mutually orthogonal projections $\mathcal{P}_m$.
Hence,
the symmetrized splitting operator is
\begin{equation*}
    \mathcal{M}^{\dagger_{\Omega_*}}+\mathcal{N}
    = \big(\mathcal{B}^{-1}+U\big)
    + \big(\mathcal{B}^{-1}-D-U\big)
    = 2\mathcal{B}^{-1}-D.
\end{equation*}
Since both $\mathcal{B}^{-1}$ and $D=\sum_{m=1}^M\mathcal{P}_mJ_*\mathcal{P}_m$ are block-diagonal with respect to the decomposition $\bigoplus_m V_m$,
we know that the positivity of $2\mathcal{B}^{-1}-D$ decouples into the $M$ conditions
\[
    \frac{2}{\beta_m}\Id_{V_m}
    -(\mathcal{P}_mJ_*\mathcal{P}_m)|_{V_m}\succ0,
    \qquad m=1,\ldots,M,
\]
These conditions are equivalent to~\eqref{eq:beta_m_condition},
since each diagonal block is self-adjoint and positive definite.
Lemma~\ref{lem:p_regular} therefore gives $\rho(\mathrm dF(P_*))<1$.
Since $F$ is continuously differentiable near $P_*$ and $F(P_*)=P_*$,
\cite[Lemma~2.7]{CKL21} gives the stated local linear convergence and error estimate.
For each $q$ with $\rho(\mathrm dF(P_*))<q<1$,
the cited lemma provides a constant $C$ that depends on $q$.
The splitting above determines the spectral radius through the cluster partition and step sizes.
Positive intra-cluster gaps (Remark~\ref{rem:gaps}) are not needed,
since the gap denominators in the linearized sweep involve only the occupied--virtual differences in~\eqref{eq:omega_inv}.
\end{proof}
\begin{remark}[Preconditioning and outer acceleration]
\label{rem:outer_acceleration}
At the linearized level,
the cluster-wise sweep can be viewed as a block Gauss--Seidel-type preconditioning of the SCF iteration.
Indeed,
the splitting~\eqref{eq:splitting} gives
\begin{align*}
    \mathrm{d}F(P_*)
    =\Id_T-(\mathcal{B}^{-1}+L)^{-1}J_*,
\end{align*}
where $\mathcal{B}^{-1}+L$ is block lower triangular and incorporates the latest cluster information within each sweep.
Standard techniques such as Anderson mixing,
Broyden-type methods,
and DIIS may also be applied to the outer map~$F$ by treating each complete sweep as one iteration.
We study only the underlying unaccelerated map in this paper.
\end{remark}

Setting $\beta_m=\beta$ in Theorem~\ref{thm:main_convergence},
we have the following corollary.
\begin{corollary}[Equal step size]
\label{cor:equal_steps}
Under Assumptions~\ref{ass:regularity}--\ref{ass:retraction},
if $\beta_1=\cdots=\beta_M=\beta$ and
\begin{align*}
    0<\beta < \frac{2}{\displaystyle
    \max_{1\le m\le M}
    \lambda_{\max}\!\left((\mathcal{P}_m J_*\mathcal{P}_m)|_{V_m}\right)},
\end{align*}
then the equal-step case of Algorithm~\ref{alg:variable_cluster} converges linearly to~$P_*$ for all $P^0\in\mathcal{M}_N$ sufficiently close to~$P_*$.
\end{corollary}

\begin{remark}[Step-size enlargement]
\label{rem:step_size}
The step-size restriction in Theorem~\ref{thm:main_convergence} is never more restrictive than the corresponding restriction for the damped SCF.
Indeed,
by Lemma~\ref{lem:self_adjoint},
$J_*$ is self-adjoint and $\mathcal{P}_m$ is an orthogonal projection in $\langle\cdot,\cdot\rangle_{\Omega_*}$.
Hence,
for every cluster $m\in\{1,\ldots,M\}$,
restricting the Rayleigh quotient of $J_*$ to $V_m\subset T_{P_*}\mathcal{M}_N$ gives $\lambda_{\max}\!\left((\mathcal{P}_m J_*\mathcal{P}_m)|_{V_m}\right) \le \lambda_{\max}(J_*)$.
Consequently,
the admissible step size for each cluster is at least as large as the admissible step size of the damped SCF:
$\beta_m^{\max}:= 2/\lambda_{\max}\!\left((\mathcal{P}_m J_*\mathcal{P}_m)|_{V_m}\right) \ge 2/\lambda_{\max}(J_*)=:\beta_{\mathrm{global}}^{\max}$.
\end{remark}

\subsection{Spectral bounds and optimal step sizes}
\label{subsec:spectral_bounds}

From Section~\ref{subsec:main_convergence},
we see that the largest eigenvalues of the diagonal blocks $\mathcal{P}_mJ_*\mathcal{P}_m$'s determine the sufficient step size conditions in Theorem~\ref{thm:main_convergence}.
To further analyze the optimal step-size conditions,
we need to estimate the lower and upper bounds for spectrum of these diagonal blocks, 
which are expressed in terms of the following gaps.

\begin{definition}
\label{def:cluster_gap}
For the $m$-th cluster,
the cluster-virtual gap is defined as $\Delta_m := \epsilon_{N+1} - \max_{i\in\mathbb{I}_m}\epsilon_i$.
We also define the cluster spectral width $\Gamma_m := \epsilon_{N_b} - \min_{i\in\mathbb{I}_m}\epsilon_i$.
\end{definition}
\par Note that $\Delta_m\ge\nu=\epsilon_{N+1}-\epsilon_N$ for all $m$,
with equality for the cluster containing the highest occupied orbital.
With the gaps above, we can now give the following estimates for the spectrum of every diagonal block $\mathcal{P}_mJ_*\mathcal{P}_m$. 

\begin{proposition}
\label{prop:eigenvalue_bounds}
For each cluster~$m$,
denote by $\lambda_{\min}^{(m)}$ and $\lambda_{\max}^{(m)}$ the smallest and largest eigenvalues of $\mathcal{P}_mJ_*\mathcal{P}_m$ on $V_m$ (with respect to $\langle\cdot,\cdot\rangle_{\Omega_*}$).
Then
\begin{equation*}
    \lambda_{\min}^{(m)}
    \ge \frac{\eta}{\Gamma_m},
    \qquad
    \lambda_{\max}^{(m)}
    \le 1 + \frac{\|\mathcal{P}_mK_*\mathcal{P}_m\|_{\mathrm{op}}}
    {\Delta_m},
\end{equation*}
where $\|\cdot\|_{\mathrm{op}}$ denotes the operator norm induced by $\|\cdot\|_F$.
Consequently,
the condition number of the $m$-th cluster operator satisfies
\begin{equation}
    \kappa_m:=
    \frac{\lambda_{\max}^{(m)}}{\lambda_{\min}^{(m)}}
    \le
    \frac{\Gamma_m}{\eta}
    \left(1+
    \frac{\|\mathcal{P}_mK_*\mathcal{P}_m\|_{\mathrm{op}}}{\Delta_m}
    \right).
    \label{eq:condition_bound_general}
\end{equation}
\end{proposition}

\begin{proof}
For $X_m\in V_m$ with $X_m\ne0$,
since $J_*=\Id_T+\Omega_*^{-1}K_*$,
\begin{equation}
    \langle X_m, J_*X_m\rangle_{\Omega_*}
    = \langle X_m, X_m\rangle_{\Omega_*}
    + \langle X_m, K_*X_m\rangle_F,
    \label{eq:rayleigh_expand}
\end{equation}
where we used $\langle X_m,\Omega_*^{-1}K_*X_m\rangle_{\Omega_*} =\langle\Omega_*X_m,\Omega_*^{-1}K_*X_m\rangle_F =\langle X_m,K_*X_m\rangle_F$.
By the second-order condition~\eqref{eq:second_order},
\[
    \langle X_m,J_*X_m\rangle_{\Omega_*}
    = \langle X_m,(\Omega_*+K_*)X_m\rangle_F
    \ge \eta\|X_m\|_F^2 .
\]
Using the diagonal action of $\Omega_*$ on~$V_m$,
$\langle X_m,X_m\rangle_{\Omega_*} \le \Gamma_m\|X_m\|_F^2$,
which means $\lambda_{\min}^{(m)}\ge\eta/\Gamma_m$.
For the upper bound,
the diagonal action~\eqref{eq:omega_diagonal} gives
\begin{equation}\label{eq_XmXm_lowerbound}
    \langle X_m,X_m\rangle_{\Omega_*}
    \ge \Delta_m\,\|X_m\|_F^2,
    \qquad X_m\in V_m.
\end{equation}
Since $\mathcal{P}_mX_m=X_m$,
we have $\langle X_m,K_*X_m\rangle_F \le \|\mathcal{P}_mK_*\mathcal{P}_m\|_{\mathrm{op}}\,\|X_m\|_F^2$,
which,
together with \eqref{eq:rayleigh_expand} and \eqref{eq_XmXm_lowerbound},
yields
\[
    \frac{\langle X_m,J_*X_m\rangle_{\Omega_*}}
         {\langle X_m,X_m\rangle_{\Omega_*}}
    \le 1+
    \frac{\|\mathcal{P}_mK_*\mathcal{P}_m\|_{\mathrm{op}}}{\Delta_m}.
\]
Combining the lower and upper bounds,
we obtain~\eqref{eq:condition_bound_general}.
\end{proof}

\begin{remark}[Optimal step size and conditioning]
\label{rem:optimal_step}
The optimal step size for the corresponding block-restricted local iteration on~$V_m$ is
\begin{equation}
    \beta_{\mathrm{opt}}^{(m)}
    = \frac{2}{\lambda_{\min}^{(m)}+\lambda_{\max}^{(m)}},
    \label{eq:beta_opt}
\end{equation}
Indeed,
the eigenvalues of this restricted iteration are $1-\beta_m\lambda$ with $\lambda\in[\lambda_{\min}^{(m)},\lambda_{\max}^{(m)}]$.
Balancing the magnitudes at the two endpoints yields \eqref{eq:beta_opt}.
The corresponding block-restricted spectral radius is $\sigma^{(m)}=(\kappa_m-1)/(\kappa_m+1)$,
which provides a local reference for the full sweep.
Since $\Gamma_m=\epsilon_{N_b}-\min_{i\in\mathbb{I}_m}\epsilon_i$ may grow under PDE discretization refinement~\cite[Section~3.3]{CKL21},
the general bound~\eqref{eq:condition_bound_general} does not imply mesh-independent conditioning from nondegeneracy alone.
Under the uniform coercivity assumption for planewave electronic-structure discretizations~\cite{CCM12},
one has $\lambda_{\min}^{(m)}\ge\widetilde\eta$.
Alternatively,
$K_*\succeq0$ gives $\lambda_{\min}^{(m)}\ge1$,
as in reduced Hartree--Fock-type models with a convex nonlinear interaction energy~\cite{LCD+03}.
Thus,
setting $c_m=\widetilde\eta$ and $c_m=1$ in the respective cases gives $\kappa_m\le\frac{1}{c_m}\left(1+ \frac{\|\mathcal{P}_mK_*\mathcal{P}_m\|_{\mathrm{op}}}{\Delta_m}\right)$.
This bound is mesh-independent if the local coupling norm is uniformly bounded and $\Delta_m$ stays away from zero.
Small cluster-virtual gaps,
often near the Fermi level,
may still require smaller steps.
\end{remark}

\begin{remark}[Local rate comparison with the damped SCF]
\label{rem:local_rate_comparison}
Assume that the inter-cluster coupling vanishes,
so that $L=U=0$.
With the locally optimal step sizes~\eqref{eq:beta_opt},
the derivative of Algorithm~\ref{alg:variable_cluster} is block diagonal and satisfies
\[
    \rho(\mathrm{d}F(P_*))
    = q_{\rm cw}^{\rm opt}
    := \max_{1\le m\le M}\frac{\kappa_m-1}{\kappa_m+1}
    \le \frac{\kappa_*-1}{\kappa_*+1}
    =: q_{\rm dSCF}^{\rm opt},
\]
where $\kappa_*:=\lambda_{\max}(J_*)/\lambda_{\min}(J_*)$.
The inequality follows from $\kappa_m\le\kappa_*$ and can be strict when the extreme eigenvalues of $J_*$ belong to different clusters.
By continuity,
a strict advantage persists for sufficiently weak inter-cluster coupling and sufficiently small perturbations of the optimal step sizes,
although no ordering is asserted in general.
\end{remark}

\begin{remark}[Role of various spectral gaps]
\label{rem:gaps}
Three types of spectral gaps arise in the cluster-wise SCF:
\begin{enumerate}
\item \emph{Inter-cluster gap} (spacing between clusters of occupied eigenvalues):
determines whether the contour $\mathcal{C}_m$ can be drawn to separate different clusters,
i.e.,
whether the algorithm is well-defined in the sense of Remark~\ref{rem:local_well_defined} (Assumption~\ref{ass:spectral}).
\item \emph{Cluster-virtual gap} $\Delta_m$:
controls the step size and convergence rate through Proposition~\ref{prop:eigenvalue_bounds}.
\item \emph{Intra-cluster gap} (spacing within a single cluster):
may vanish without affecting the smoothness of the cluster projector,
provided the cluster remains separated from the remaining spectrum.
\end{enumerate}
\end{remark}

\section{Numerical experiments}
\label{sec:numerics}

We present numerical experiments that illustrate the local convergence analysis and assess the performance of Algorithm~\ref{alg:variable_cluster}.
We consider both the equal-step case $\beta_1=\cdots=\beta_M$ and the cluster-dependent-step case with distinct $\beta_m$,
using the damped SCF iteration \cite{CKL21} as a baseline.
In the figures and tables,
``dSCF'' denotes the damped SCF and ``alg1'' denotes Algorithm~\ref{alg:variable_cluster}.
The equal-step and cluster-dependent-step cases of ``alg1'' are distinguished by a scalar $\beta$ and a vector $(\beta_1,\ldots,\beta_M)$,
respectively.
For a contiguous occupied partition $\{\mathbb I_m\}_{m=1}^M$,
its block sizes are reported as $(|\mathbb I_1|,\ldots,|\mathbb I_M|)$ in increasing eigenvalue order.
One complete sweep over all occupied clusters is counted as one iteration of the cluster-wise SCF algorithm.
Within each comparison,
all methods start from the same initial iterate.
Unless otherwise stated,
convergence is declared when the model-specific residual defined below is smaller than $10^{-8}$.

Two examples are considered.
The first is an all-electron restricted Hartree--Fock calculation in a Gaussian basis.
This inexpensive setting is used to examine the predicted local rates,
the observed stable step-size ranges,
and the influence of occupied-cluster partitions.
The second is a finite element method for the Kohn--Sham model,
to explore the practical performance of the cluster-wise SCF algorithm in a more realistic setting.
All computations were performed on a workstation with an Intel Core i7-13790F CPU (16 cores,
24 threads) and 64 GB memory.

\subsection{Restricted Hartree--Fock model with Gaussian basis}\label{sec:small}

We consider stretched water using the RHF model with the 6-31G basis set,
as implemented in PySCF~\cite{PySCF18}.
After discretization in a Gaussian basis,
the closed-shell RHF equations become
\begin{align}
    F(D_*)C_* &= SC_*\Lambda_*,\qquad C_*^TSC_*=I_N,
    \qquad D_*=2C_*C_*^T,
    \label{eq:rhf_discrete}
\end{align}
In \eqref{eq:rhf_discrete},
$C_*\in\mathbb R^{N_b\times N}$ contains the occupied orbital coefficients,
$S$ is the overlap matrix,
and $F(D_*)=h_{\rm core}+V_{\rm HF}(D_*)$ is the discretized Fock matrix.
With $X=S^{-1/2}$,
we work with the rank-$N$ projector $P\in\mathcal M_N$ and set $D(P)=2XPX^T$ and $H(P)=X^TF(D(P))X$.
If $\{u_i(P)\}_{i\in\mathbb O}$ are the eigenvectors associated with the $N$ smallest eigenvalues of $H(P)$,
the SCF map is $\Phi(P):=\sum_{i\in\mathbb{O}} u_i(P)u_i(P)^T$.
At the self-consistent solution,
$\Phi(P_*)=P_*$.
Direct diagonalization is used throughout.
The tightly converged PySCF solution defines the reference projector $P_*$,
for which $\|\Phi(P_*)-P_*\|_F<10^{-14}$.
Here $N_b=13$ and $N=5$.
The occupied eigenvalues of the converged Fock matrix are
\[
 -20.6473,\quad -1.2109,\quad -0.4995,\quad -0.4986,\quad -0.4683,
\]
and we use a two-cluster partition consisting of contiguous blocks of sizes $(2,3)$ in this eigenvalue ordering.

\begin{figure}[htbp]
\centering
\subfigure[Step-size scan.]{
\begin{minipage}[t]{0.48\textwidth}
\centering
\includegraphics[width=1.0\linewidth]{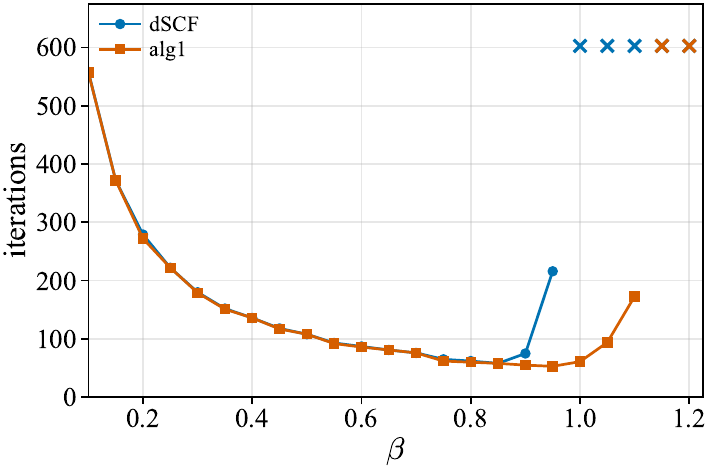}
\end{minipage}\label{fig:small_beta_scan}
}\hfill%
\subfigure[Residual histories.]{
\begin{minipage}[t]{0.48\textwidth}
\centering
\includegraphics[width=1.0\linewidth]{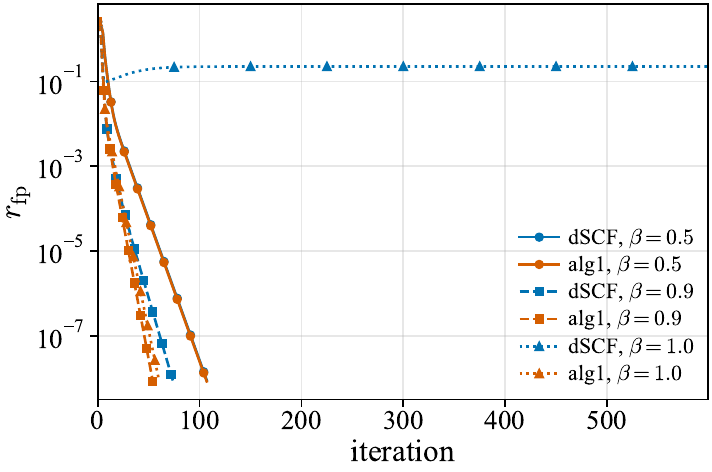}
\end{minipage}\label{fig:small_residual_histories}
}\par\medskip
\subfigure[Linearized-rate check.]{
\begin{minipage}[t]{0.48\textwidth}
\centering
\includegraphics[width=1.0\linewidth]{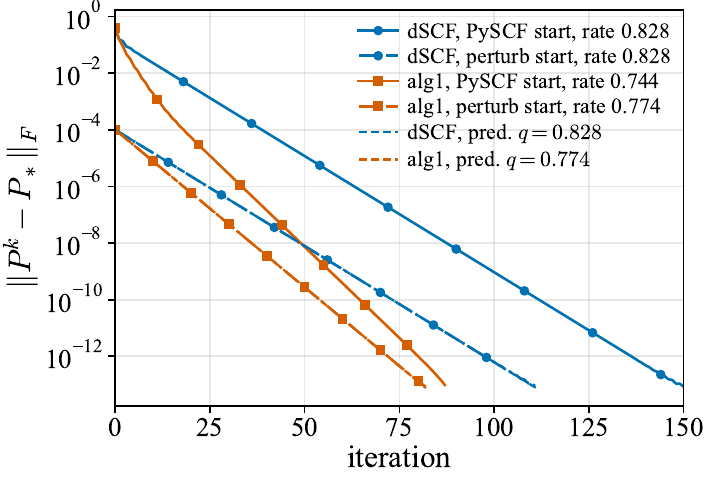}
\end{minipage}\label{fig:small_theory_curves}
} \caption{RHF calculations for stretched water with the 6-31G basis set.
Crosses indicate runs that do not converge within the iteration limit.}
    \label{fig:small_main}
\end{figure}

We compare the equal-step case of Algorithm~\ref{alg:variable_cluster},
which applies the updates sequentially on the two occupied clusters,
with the damped SCF iteration in~\cite{CKL21}.
Both methods are implemented in the same orthonormal projector and use the same spectral retraction.
More precisely,
for a symmetric matrix~$A$,
we set $R(A)=\sum_{i\in\mathbb{O}} q_iq_i^T$,
where $q_1,\ldots,q_N$ are the eigenvectors associated with the largest $N$ eigenvalues of~$A$.
Thus a damped step is implemented as $R(P+\beta\Pi_P(\Delta))$,
with $\Delta=\Phi(P)-P$ for the damped SCF and $\Delta=P_{m,\mathrm{new}}-P_{m,\mathrm{old}}$ for the cluster-wise substep.
We monitor the fixed-point residual $r_{\rm fp}^k=\|\Phi(P^k)-P^k\|_F$,
with tolerance $10^{-8}$ in the global tests in Figures~\ref{fig:small_beta_scan} and~\ref{fig:small_residual_histories}.
For the local-rate test,
we compare error histories with linearized predictions as in~\cite[Section~4.4]{CKL21}.
We fix $\beta=0.9$ and plot the absolute projector error $e_k=\|P^k-P_*\|_F$ from both the default PySCF initial guess and a $10^{-4}$ perturbation of $P_*$ in the rate-limiting eigendirection of the corresponding linearized map.
The curves are run until $e_k<10^{-13}$.
The dashed lines show the linearized prediction $e_k\approx e_0q^k$,
where $q$ is computed independently as the spectral radius of the finite-difference Jacobian at~$P_*$.
For the standard and cluster-wise maps,
$q_{\rm dSCF}=0.828$ and $q_{\rm cl}=0.774$,
respectively.
Figure~\ref{fig:small_beta_scan} first compares the admissible step sizes.
Based on this scan,
the representative choices $\beta=0.5,0.9,$ and $1.0$ are examined in Figure~\ref{fig:small_residual_histories}.
The difference at $\beta=0.9$ then motivates the local-rate check in Figure~\ref{fig:small_theory_curves}.

Figure~\ref{fig:small_beta_scan} shows that the equal-step cluster-wise algorithm has a larger observed stable range and a slightly smaller best iteration count,
in agreement with Remark~\ref{rem:step_size}.
At $\beta=1.0$,
the damped SCF does not reach the tolerance within 600 iterations,
whereas Algorithm~\ref{alg:variable_cluster} converges.
The best counts over the scan are 58 and 53 iterations,
respectively.
Figure~\ref{fig:small_residual_histories} shows similar histories at $\beta=0.5$,
faster Algorithm~\ref{alg:variable_cluster} convergence at $\beta=0.9$,
and different stability at $\beta=1.0$.
At $\beta=0.9$,
close to the empirically optimal values $0.85$ and $0.95$ in Figure~\ref{fig:small_beta_scan},
Figure~\ref{fig:small_theory_curves} gives fitted rates $0.828$ and $0.774$ for the damped SCF and Algorithm~\ref{alg:variable_cluster},
in agreement with $q_{\rm dSCF}$ and $q_{\rm cl}$.
This observed rate advantage is qualitatively consistent with Remark~\ref{rem:local_rate_comparison}.
Thus $q_{\rm cl}<q_{\rm dSCF}$ is reflected both in the steeper local decay and in the PySCF-start run,
where the equal-step cluster-wise algorithm reaches $e_k<10^{-13}$ by $k=87$,
compared with $k=150$ for the damped SCF.

We also use the same example to test the gap discussion in Remark~\ref{rem:gaps}.
Table~\ref{tab:small_partitions} compares the damped SCF iteration with the equal-step case of Algorithm~\ref{alg:variable_cluster} under four contiguous occupied-cluster partitions in the ordering of the converged occupied eigenvalues.
The partitions $C_1$,
$C_2$,
$C_3$,
and $C_4$ have block sizes $(2,3)$,
$(1,4)$,
$(3,2)$,
and $(2,1,2)$,
respectively.
The partitions $C_3$ and $C_4$ separate the third and fourth occupied eigenvalues,
whose gap is only about $9.6\times 10^{-4}$.
Thus they deliberately introduce a small inter-cluster gap while leaving the cluster-virtual gap unchanged.
The notation $>600$ denotes failure to reach the tolerance within 600 iterations.

\begin{table}[htbp]
    \centering
    \setlength{\tabcolsep}{5pt}
    \begin{tabular}{c|c|c|c|c|c}
    \hline
    $\beta$ & dSCF & $C_1$ & $C_2$ & $C_3$ & $C_4$ \\
    \hline
    0.5 & 108 & 108 & 108 & 104 & 105 \\
    0.7 & 76  & 76  & 76  & 74  & 74  \\
    0.9 & 75  & 55  & 73  & 55  & 55  \\
    1.0 & $>600$ & 61 & $>600$ & 48 & 50 \\
    \hline
    \end{tabular}
    \caption{Partition study.}
    \label{tab:small_partitions}
\end{table}

\begin{figure}[htbp]
\centering
\subfigure[Partition residual histories.]{
\begin{minipage}[t]{0.48\textwidth}
\centering
\includegraphics[width=\linewidth]{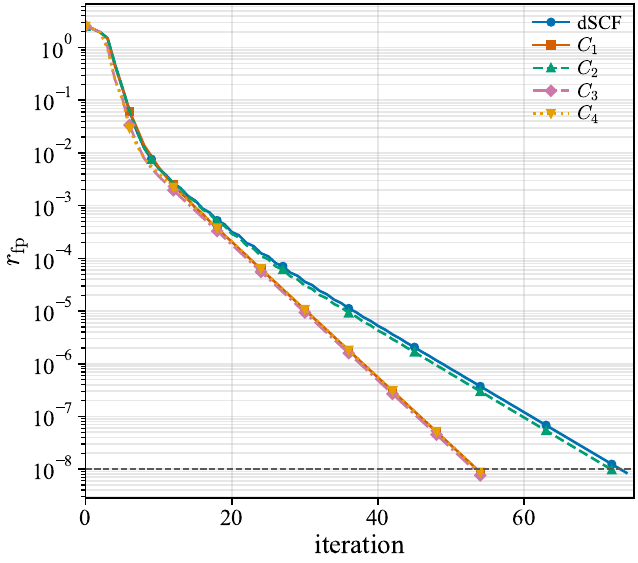}
\end{minipage}\label{fig:small_partition_curves}
}\hfill%
\subfigure[Cluster-dependent step sizes.]{
\begin{minipage}[t]{0.48\textwidth}
\centering
\includegraphics[width=\linewidth]{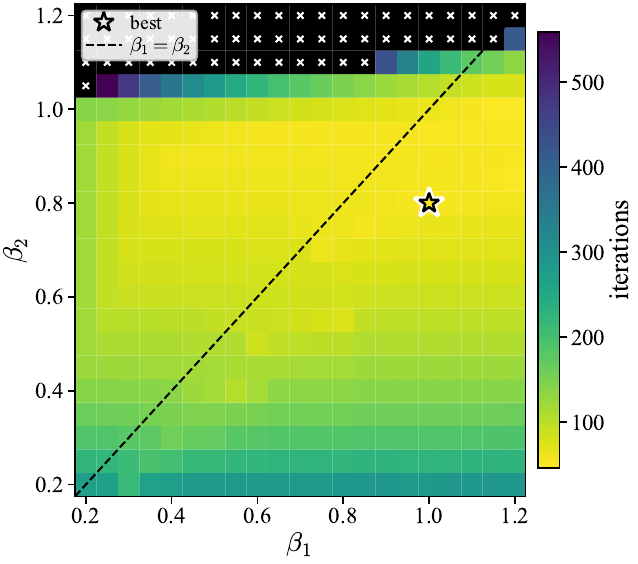}
\end{minipage}\label{fig:small_alg2_heatmap}
} \caption{Partition test with $\beta=0.9$ and cluster-dependent-step test.
Black heatmap entries indicate runs that did not reach $r_{\rm fp}<10^{-8}$ within 600 iterations.}
\label{fig:small_cluster_tests}
\end{figure}

Table~\ref{tab:small_partitions} and Figure~\ref{fig:small_partition_curves} show that Algorithm~\ref{alg:variable_cluster} does not introduce the opposite failure mode.
Whenever the damped SCF iteration converges,
all four cluster-wise partitions converge in no more iterations.
For $\beta=1.0$,
where the damped SCF iteration fails,
the partition $C_2$ also fails,
while $C_1$,
$C_3$,
and $C_4$ converge.
In particular,
the two partitions that separate the third and fourth occupied eigenvalues still converge in 55 iterations for $\beta=0.9$ and remain convergent for $\beta=1.0$.
Thus the small inter-cluster gap does not impair convergence in these tests,
consistent with its absence from the denominators in the linearization discussed in Remark~\ref{rem:gaps}.

We next test the cluster-dependent-step case of Algorithm~\ref{alg:variable_cluster},
scanning the two-dimensional space of step-size pairs $(\beta_1,\beta_2)$ for the two clusters,
with results shown in Figure~\ref{fig:small_alg2_heatmap}.
The diagonal $\beta_1=\beta_2$ corresponds to the equal-step case,
while off-diagonal entries allow the core and valence occupied clusters to use different damping strengths.
Figure~\ref{fig:small_alg2_heatmap} shows that the best choice is not constrained to the diagonal.
The fastest tested pair is $(\beta_1,\beta_2)=(1.0,0.8)$,
which converges in 46 iterations,
compared with 53 iterations for the best diagonal point and 58 iterations for the best damped SCF run.
Thus the experiment separates the two advantages of the proposed approach:
the cluster sweep improves the stability and convergence rate for a single damping parameter,
and cluster-dependent step sizes further improve the iteration count by adapting the step size to the different spectral scales of the occupied clusters.

\subsection{Kohn--Sham model with finite element discretization}

We next test Algorithm~\ref{alg:variable_cluster} on the benzene molecule in Kohn--Sham DFT.
The Kohn--Sham equation is discretized by the $P_1$-conforming finite element on tetrahedral mesh,
leading to a generalized eigenvalue problem of order $N_b$ with overlap matrix $S\neq I_{N_b}$,
where $N_b$ is the number of degrees of freedom.
We use the Perdew--Zunger LDA exchange-correlation potential~\cite{PZ81} and compute $N=21$ occupied orbitals.
The computational domain is the rectangular box $G:= (-12,12)\times(-12,12)\times(-8,8)$ with homogeneous Dirichlet boundary conditions for the orbitals.
Starting from the initial tetrahedral mesh,
we perform four adaptive refinements guided by the residual-based error indicator in~\cite{CDGHZ14},
yielding a mesh with roughly \(5\times10^4\) degrees of freedom.
The algorithm is implemented in the $S$-inner product as described in Remark~\ref{rem:generalized}.
Unless otherwise stated,
the default occupied partition consists of contiguous blocks of sizes $(6,6,9)$ in the ordering of the converged occupied eigenvalues.
We use $r_{\rho}^k=\|\rho^{k+1}-\rho^k\|_{L^2(G)}$ to monitor convergence,
where $\rho^k$ is the electron density associated with~$P^k$.
The Hartree potential associated with the current density is obtained from the finite element approximation of $-\Delta V_{\rm H}=4\pi\rho$.
Its Dirichlet boundary values are computed by a multipole expansion truncated at order six.
The resulting Poisson system is solved by the conjugate gradient method,
initialized with the Hartree potential from the preceding substep.
After the first three sweeps,
its relative tolerance is set to $10^{-3}r_{\rho}^k$ and clipped to $[10^{-13},10^{-8}]$.
The resulting Hartree potential is then used to assemble the Kohn--Sham Hamiltonian.
Every generalized eigenvalue problem is solved to a tolerance of $10^{-11}$ by the additive local multilevel Jacobi--Davidson method in Appendix~\ref{app:pamljd}.
Its local multilevel corrections have linear computational complexity,
while the Rayleigh--Ritz procedure restricts the target eigenvalue computation to a small trial space initialized by all occupied-state approximations.
After each eigensolve,
the returned cluster block defines $P_{m,\mathrm{new}}$ for Algorithm~\ref{alg:variable_cluster}.
The subsequent $S$-metric spectral retraction selects the eigenspace corresponding to the largest $N$ eigenvalues of the updated matrix in orthonormal coordinates.
The density is then recomputed from the resulting occupied orbitals.

\begin{figure}[htbp]
\centering
\subfigure[Step-size scan.]{
\begin{minipage}[t]{0.45\textwidth}
\centering
\includegraphics[width=1.0\linewidth]{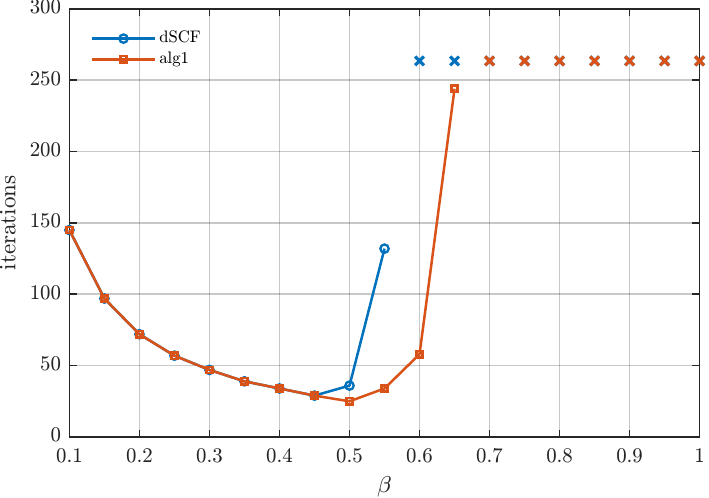}
\end{minipage}\label{fig:large_beta_scan}
}
\subfigure[Error histories.]{
\begin{minipage}[t]{0.45\textwidth}
\centering
\includegraphics[width=1.0\linewidth]{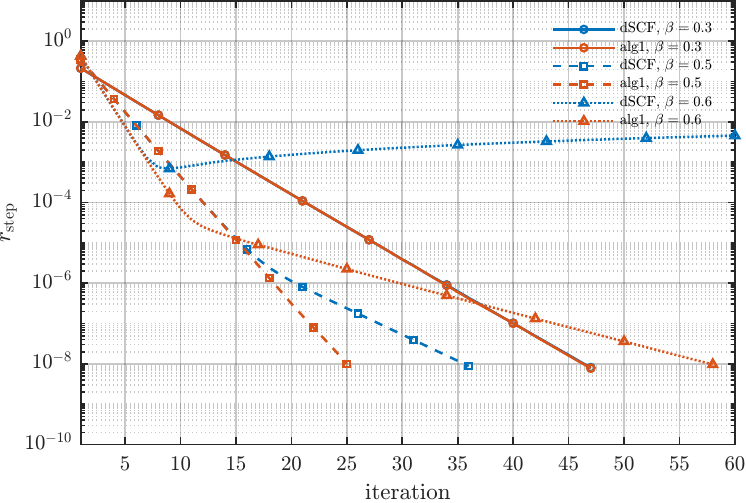}
\end{minipage}\label{fig:large_beta_histories}
}\par\medskip
\subfigure[CPU time scan.]{
\begin{minipage}[t]{0.45\textwidth}
\centering
\includegraphics[width=1.0\linewidth]{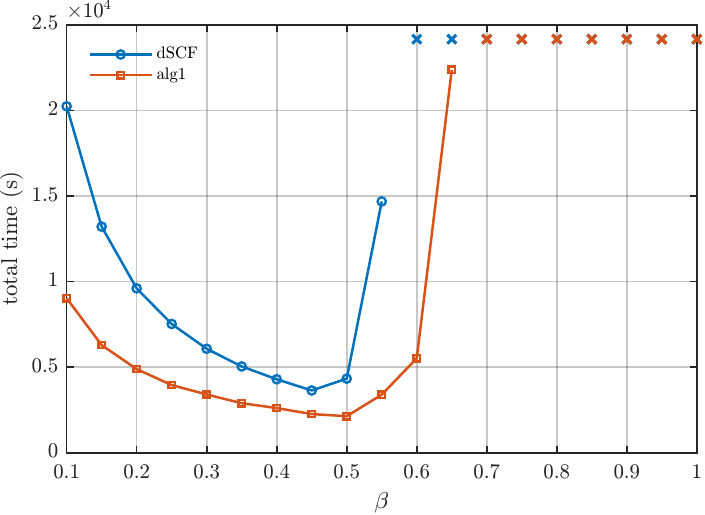}
\end{minipage}\label{fig:large_beta_time_scan}
}
\subfigure[Cluster partitions.]{
\begin{minipage}[t]{0.45\textwidth}
\centering
\includegraphics[width=1.0\linewidth]{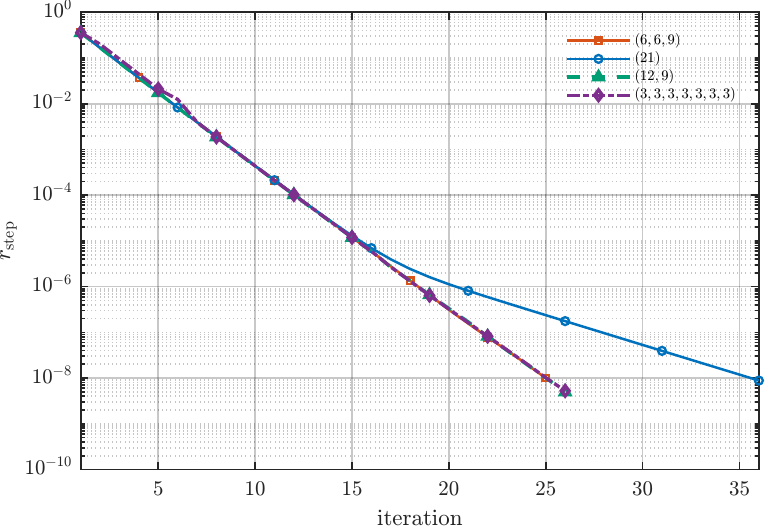}
\end{minipage}\label{fig:large_clustering}
} \caption{Finite-element benzene test for the equal-step case of Algorithm~\ref{alg:variable_cluster} compared with the damped SCF.}
    \label{fig:large_alg1_summary}
\end{figure}
Figure~\ref{fig:large_alg1_summary} compares the damped SCF iteration with the equal-step case of Algorithm~\ref{alg:variable_cluster}.
We use the default three-cluster partition obtained from the converged occupied spectrum.
Figures~\ref{fig:large_beta_scan} and~\ref{fig:large_beta_time_scan} scan the step size and report the iteration counts and CPU times,
respectively.
The reported CPU times include the Hartree solves,
Hamiltonian assembly,
generalized eigenvalue solves,
and density updates.
Based on Figure~\ref{fig:large_beta_scan},
we select the representative choices $\beta=0.3,0.5,$ and $0.6$ and plot their histories of $r_{\rho}^k$ in Figure~\ref{fig:large_beta_histories}.
Figure~\ref{fig:large_clustering} provides a separate comparison of partitions with $(21)$,
$(12,9)$,
$(6,6,9)$,
and $(3,3,3,3,3,3,3)$ at $\beta=0.5$.
Figures~\ref{fig:large_beta_scan} and~\ref{fig:large_beta_time_scan} indicate comparable performance at small step sizes.
At $\beta=0.5$,
however,
the equal-step cluster-wise algorithm converges in 25 rather than 36 iterations and reduces the CPU time from about $4.3\times10^3$ to $2.1\times10^3$ seconds.
At $\beta=0.6$,
the damped SCF iteration becomes unstable while Algorithm~\ref{alg:variable_cluster} still converges.
Figure~\ref{fig:large_beta_histories} makes this transition visible.
The error curves are close at $\beta=0.3$,
separate at $\beta=0.5$,
and have different stability at $\beta=0.6$.
Figure~\ref{fig:large_clustering} gives a similar picture across cluster partitions.
The multi-cluster curves remain close and all improve over the one-cluster baseline.
The gain therefore comes mainly from the sequential sweep and is not sensitive to moderate changes in the partition.
These observations extend the step-size and gap behavior predicted in Remarks~\ref{rem:step_size} and~\ref{rem:gaps} to the finite element setting,
with corresponding reductions in CPU time.

\begin{figure}[htbp]
\centering
\subfigure[Selected residual histories.]{
\begin{minipage}[t]{0.48\textwidth}
\centering
\includegraphics[width=1.0\linewidth]{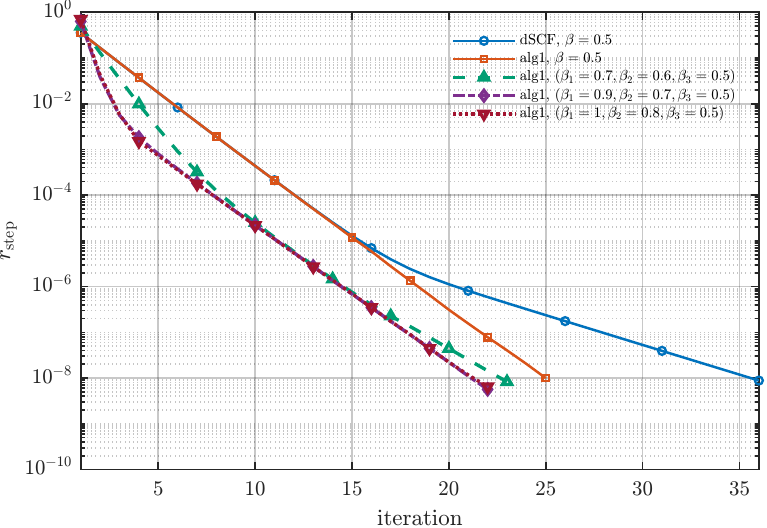}
\end{minipage}\label{fig:large_alg2_selected}
}\hfill%
\subfigure[Mesh-refinement timing.]{
\begin{minipage}[t]{0.48\textwidth}
\centering
\includegraphics[width=1.0\linewidth]{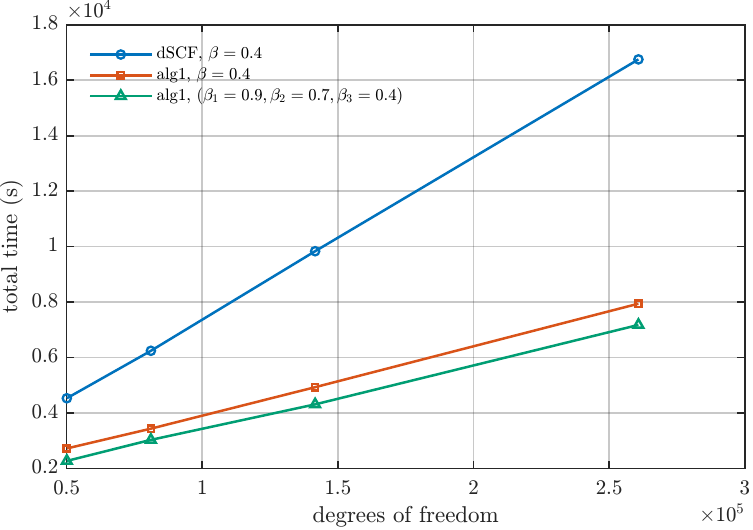}
\end{minipage}\label{fig:large_timing}
} \caption{Finite element benzene test for cluster-dependent-step case of Algorithm~\ref{alg:variable_cluster}.}
    \label{fig:large_alg2_summary}
\end{figure}

Then we test the cluster-dependent-step case of Algorithm~\ref{alg:variable_cluster} with three step sizes.
The selected parameters use larger steps for the lower occupied clusters and a smaller step for the higher occupied cluster.
Figure~\ref{fig:large_alg2_selected} shows that this choice further reduces the iteration count.
The tested cluster-dependent-step runs reach the tolerance in 22--23 iterations,
compared with 25 iterations for the equal-step cluster-wise algorithm with $\beta=0.5$ and 36 iterations for the damped SCF with the same scalar step size.
This improvement illustrates the benefit of cluster-dependent damping anticipated by Remark~\ref{rem:step_size}.
Figure~\ref{fig:large_timing} reports timing results on the four successively refined meshes.
The damped and the equal-step cluster-wise SCF algorithm are compared with the same scalar step size $\beta=0.4$,
and the cluster-dependent-step case of Algorithm~\ref{alg:variable_cluster} uses the step-size vector $(\beta_1,\beta_2,\beta_3)=(0.9,0.7,0.4)$.
On the finest mesh in this test,
the damped SCF takes about $1.7\times 10^4$ seconds,
whereas the equal-step cluster-wise SCF algorithm takes about $7.9\times 10^3$ seconds and the cluster-dependent-step case about $7.2\times 10^3$ seconds.
Thus the two advantages observed in Section~\ref{sec:small} persist under mesh refinement.

\section{Conclusion}
\label{sec:conclusion}

We propose a cluster-wise SCF algorithm for manifold optimization problems with a clustered occupied spectrum.
We prove that one full sweep is governed by a block Gauss--Seidel-type splitting of the SCF residual Jacobian,
leading to explicit cluster-wise step-size conditions for both equal and cluster-dependent step sizes.
These conditions are no more restrictive than the damped SCF bound.
The spectral estimates further identify the quantities which control local conditioning and explain why clusters near the Fermi level remain the limiting ones.
\par Numerical experiments on Hartree--Fock and Kohn--Sham models support the predicted stability enlargement and show reduced computational time in the tested finite element discretizations.
The present theory uses prescribed step sizes and exact target-cluster projectors.
Developing adaptive step-size strategies and establishing convergence when the target cluster subspaces are computed inexactly are important directions for future work.

\section*{Acknowledgments}
The authors used OpenAI ChatGPT to assist with language editing.
The authors assume responsibility for all content.

\appendix
\section{Additive local multilevel Jacobi--Davidson method}
\label{app:pamljd}

At a fixed SCF substep,
let $A_L,S_L\in\mathbb{R}^{n_L\times n_L}$ be the symmetric Hamiltonian and mass matrices on the finest finite element space $V_L$,
where $S_L$ is positive definite.
The adaptive meshes generate nested spaces $V_0\subset\cdots\subset V_L$.
We denote by $I_\ell^L:V_\ell\to V_L$ the prolongation and by $I_{\ell,\mathrm{loc}}^L$ its restriction to the local degrees of freedom associated with refinement at level~$\ell$.
For $\ell=L$,
this is the corresponding column restriction of the identity.
Here $n_\ell=\dim(V_\ell)$ and $I_t$ denotes the identity matrix of order~$t$.
Set $A_0=(I_0^L)^T A_L I_0^L, S_0=(I_0^L)^T S_L I_0^L$,
and let $X_0\in\mathbb{R}^{n_0\times N}$ contain the first $N$ coarse-grid eigenvectors,
normalized by $X_0^TS_0X_0=I_N$.

Suppose that $X^{(0)}=[x_1^{(0)},\ldots,x_N^{(0)}]$ and $\Lambda^{(0)}=\diag(\lambda_1^{(0)},\ldots,\lambda_N^{(0)})$ are the available approximations to the occupied eigenpairs,
with $(X^{(0)})^TS_LX^{(0)}=I_N$,
and that the target cluster is $\mathcal I=\{r,\ldots,s\}\subset\mathbb{O}$.
Here $X^{(0)}$ is an auxiliary basis for initializing the eigensolver,
distinct from the damped SCF iterate.
For a current target pair $(\lambda_i,x_i)$,
define $r_i=A_Lx_i-\lambda_iS_Lx_i, D_{\ell,i}=\diag\!\left((I_{\ell,\mathrm{loc}}^L)^T (A_L-\lambda_iS_L)I_{\ell,\mathrm{loc}}^L\right)$.
The local additive multilevel correction is
\begin{align}
    B_i r_i
    =I_0^L(A_0-\lambda_iS_0)^{-1}
    (I_{n_0}-S_0X_0X_0^T)(I_0^L)^T r_i
    +\gamma\sum_{\ell=1}^L I_{\ell,\mathrm{loc}}^L
    D_{\ell,i}^{-1}(I_{\ell,\mathrm{loc}}^L)^T r_i,
    \label{eq:pamljd_preconditioner}
\end{align}
where $\gamma>0$ is a smoothing weight.
We use $\|v\|_{S_L}=(v^TS_Lv)^{1/2}$ below.

\begin{algorithm}
\caption{Adaptive multilevel Jacobi--Davidson method}
\label{alg:pamljd}
\begin{algorithmic}[1]
\REQUIRE $A_L$, $S_L$, $\{I_\ell^L\}_{\ell=0}^L$,
         $\{I_{\ell,\mathrm{loc}}^L\}_{\ell=1}^L$, $X^{(0)}$,
         $\Lambda^{(0)}$, target indices $r,s$, $\gamma$, tolerances
         $\tau_\lambda,\tau_r$
\ENSURE Approximations $\{(\lambda_i,x_i)\}_{i=r}^s$
\STATE Compute $A_0$, $S_0$, and $X_0$; set $W\leftarrow X^{(0)}$
\STATE Set $(\lambda_i,x_i)\leftarrow
       (\lambda_i^{(0)},x_i^{(0)})$ for $i=r,\ldots,s$
\REPEAT
    \STATE Set $\lambda_i^{\rm old}\leftarrow\lambda_i$ for
           $i=r,\ldots,s$
    \STATE Set $X_{\mathcal I}\leftarrow[x_r,\ldots,x_s]$ and
           $Q_{\mathcal I}^{\perp}\leftarrow
           I_{n_L}-X_{\mathcal I}X_{\mathcal I}^TS_L$
    \FOR{$i=r,\ldots,s$}
        \STATE Compute $r_i$ and $B_i r_i$ from
               \eqref{eq:pamljd_preconditioner}
        \STATE $t_i\leftarrow Q_{\mathcal I}^{\perp}B_i r_i$ and
               $t_i\leftarrow t_i/(t_i^TS_Lt_i)^{1/2}$
    \ENDFOR
    \STATE $W\leftarrow[W,t_r,\ldots,t_s]$
    \STATE Solve $W^TA_LWY=W^TS_LWY\Theta$ and order the Ritz values
           increasingly
    \STATE Set $(\lambda_i,x_i)\leftarrow(\Theta_{ii},Wy_i)$ for
           $i=r,\ldots,s$, where $y_i$ is the $i$-th column of $Y$
    \STATE Update $r_i\leftarrow A_Lx_i-\lambda_iS_Lx_i$ for
           $i=r,\ldots,s$
\UNTIL{$\sum_{i=r}^s|\lambda_i-\lambda_i^{\rm old}|\le\tau_\lambda$
       and $\max_{r\le i\le s}\|r_i\|_{S_L}\le\tau_r$}
\end{algorithmic}
\end{algorithm}

The returned block is used in Algorithm~\ref{alg:variable_cluster}.
Separately,
for a proper subset $\mathcal I$,
it replaces the corresponding columns of the auxiliary basis $X^{(0)}$.
A Rayleigh--Ritz step in this updated space then provides the initial eigenpair approximations for the next eigensolve.
Algorithm~\ref{alg:pamljd} combines the additive Schwarz Jacobi--Davidson construction in~\cite{LX26} with the local multilevel preconditioning strategy for adaptive meshes in~\cite{GLX26}.
The two-level domain decomposition is replaced by local additive corrections from all levels of the adaptive hierarchy.
The adaptive meshes are generated using the residual-based refinement strategy in~\cite{CDGHZ14}.
Unlike these eigensolvers,
the preceding SCF substep already provides approximations to all $N$ occupied states.
Hence the initial trial space $W$ contains the full occupied approximation,
while $p$ and $q$ only specify the cluster to be corrected.

\bibliographystyle{siamplain}
\bibliography{clusterwiseSCFv2_siam}

\end{document}